\documentclass[11pt]{amsart}
\usepackage{amsmath,amssymb,amsfonts,amsthm, amscd,indentfirst}
\usepackage{amsmath,latexsym,amssymb,amsmath,
	amscd,amsthm,amsxtra}
\usepackage{hyperref}\usepackage{url}
\usepackage{color}
\usepackage{pdfpages}
\usepackage{graphics}
\usepackage{enumitem}

\usepackage{graphicx}
\usepackage{caption}

\usepackage{epsfig,here}
\usepackage{subfigure,here}

\newtheorem{definition}{Definition}[section]
\newtheorem{theorem}{Theorem}[section]
\newtheorem{prop}{Proposition}[section]

\newtheorem{corollary}{Corollary}[section]

\newtheorem{remark}{\textbf{Remark}}[section]
\newtheorem{lemma}{\textbf{Lemma}}[section]

\def\rr{\mathbb{R}}

\def\hh{\mathbb{H}}

\def\p{\partial}

\def\a{\alpha}

\def\th{\theta}

\def\p{\partial}

\def\<{\langle}
\def\>{\rangle}
\def\div{{\rm div}}
\def\n{\nabla}

\numberwithin{equation} {section}

\begin{document}
	
	\title[A mean curvature type flow with capillary boundary]{A mean curvature type flow with capillary boundary lying on an umbilical support hypersurface in hyperbolic space}
	\author{Jinyu Guo}
\address{School of Mathematics and Statistics, FJKLMAA, Key Laboratory of Analytical Mathematics and Applications (Ministry of Education), Fujian Normal University, Fuzhou, 350117, China}
\email{guojinyu@fjnu.edu.cn}
	
	
	\begin{abstract}
		In this paper, we study a mean curvature type flow with capillary boundary lying on an umbilical support hypersurface in hyperbolic space. We derive a new Minkowski-type formula for capillary boundary hypersurface in hyperbolic space. By utilizing this formula, we design a locally constrained mean curvature type flow which preserves the volume of the bounded domain enclosed by the hypersurface and monotonically decreases its energy functional. We show that it has the long time existence and converges to an umbilical cap under a suitable condition. As an application, we solve an isoperimetric type problem for hypersurface with capillary boundary lying on an  umbilical support hypersurface in hyperbolic space.
\end{abstract}
	
	
	\maketitle
	
	\medskip
	
	
\section{Introduction}
In this article, we focus on constructing the geometric curvature flow to solve isoperimetric type problem for hypersurfaces with capillary boundary in hyperbolic space. An immersed hypersurface is said to have a {\it capillary boundary} in a domain $B$ if the hypersurface intersects the boundary $\partial B$ of $B$ at a constant contact angle $\theta\in(0,\pi)$. In particular, the capillary boundary reduces to free boundary when the contact angle $\theta=\pi/2$, which is a natural generalization of closed hypersurfaces.

In celebrated work of Guan-Li \cite{GL0}, they introduced a local constrained mean curvature type flow for closed hypersurfaces in a $(n+1)$-dimensional Euclidean space $\mathbb{R}^{n+1}$ as follows:
\begin{equation}\label{GL-Flow}
\begin{cases}{}
\partial_{t} x=(n-H\langle x, \nu\rangle) \nu & \text { in } M \times[0, T), \\
x(\cdot,0)=x_{0}& \text { in } M,
\end{cases}
\end{equation}
where $H$ denotes the mean curvature of the hypersurface $M$. They showed that the flow exists for all time and converges to a round sphere if the initial hypersurface is star-shaped.
This flow has subsequently been investigated further by Guan-Li \cite{GL0} and Guan-Li-Wang \cite{GLW} in space forms and more general warped product spaces. Related results can be found in \cite{AW, ACW, GL1, HL, HLW, WX1} and the references therein.

For capillary boundary case, Wang-Xia \cite{WX3} initiated a locally constrained Guan-Li type mean curvature type flow with free boundary in a Euclidean ball. They proposed a new concept of star-shaped hypersurfaces with free boundary in a ball and showed the long time existence and convergence of the flow to a free boundary spherical cap provided the initial hypersurface is star-shaped. Subsequently, Wang-Weng \cite{WW} extended their results to the capillary boundary hypersurface with the contact angle $\theta$ satisfying $|\cos\theta|<\frac{3n+1}{5n-1}$ by the Minkowski-type formulas with capillary boundary. On the other hand, Mei-Wang-Weng \cite{MWW} studied a Guan-Li type mean curvature flow with capillary boundary in a Euclidean half-space. By employing a new support function, they showed long time existence and convergence for the flow to a spherical cap if the initial hypersurface is starshaped and the contact angle $\theta\in(0,\pi)$.

When the ambient manifold is hyperbolic space, Qiang-Weng-Xia \cite{QWX} and Mei-Weng \cite{MW} considered a Guan-Li type mean curvature flow with free boundary and capillary boundary in a geodesic ball of hyperbolic space respectively. They proved the flow exists for all time and converges to a spherical cap if the initial hypersurface is star-shaped under a certain capillary angle condition. Recently, Chai-Chen \cite{CC} and Guo \cite{Guo} investigated a Guan-Li type mean curvature flow with capillary boundary supported on a totally geodesic hyperplane and a horosphere in hyperbolic space respectively and obtained analogous existence and convergence results. For other interesting results concerning geometric flows of hypersurfaces with free boundary and capillary boundary, we refer the reader to \cite{HWYZ, LS, MW0, SWX, WWX, WengX} and the references therein.

It is well-known that an umbilical hypersurface in space forms has constant principal curvature $\kappa\in\mathbb{R}$. By a choice of orientation (or normal vector field $\bar N$), we may assume $\kappa\in [0, \infty)$. One can see that totally geodesic hyperplanes $(\kappa=0)$ and geodesic spheres $(\kappa>0)$ are all complete umbilical hypersurfaces in a Euclidean space and spherical space, while in hyperbolic space the family of all complete umbilical hypersurfaces includes geodesic spheres $(\kappa>1)$, equidistant hypersurfaces $(0<\kappa<1)$, horospheres $(\kappa=1)$ and totally geodesic hyperplanes $(\kappa=0)$. Unlike geodesic spheres. Equidistant hypersurfaces, horospheres and totally geodesic hyperplanes, which are called {\it umbilical support hypersurfaces}, are all non-compact umbilical hypersurfaces in hyperbolic space (see e.g \cite{RAF, RAF3}).

In this paper, we first establish a new Minkowski-type formula for hypersurface with capillary boundary in hyperbolic space. Using this formula, we then study a locally constrained Guan-Li type mean curvature flow with capillary boundary lying on an umbilical support hypersurface in hyperbolic space.

From now on, we denote a $(n+1)$-dimensional hyperbolic space $\hh^{n+1}$ by upper half-space model as follows:
\begin{eqnarray}\label{half-space}
\hh^{n+1}=\{x=(x_{1}, x_{2},\cdots,x_{n+1})\in \rr^{n+1}_+: x_{n+1}>0\},\quad \bar g=\frac{1}{x_{n+1}^2}\delta.
\end{eqnarray}

In this model, an {\it umbilical support domain}, up to a hyperbolic isometry, is denoted by
\begin{equation}\label{horoball}
\mathcal{P}_{\phi}:=\{x\in\mathbb{R}^{n+1}_{+}:\cos\phi\, (x_{n+1}-c)+\sin\phi\, x_{1}>0\},
\end{equation}
where $c$ is a positive constant and $\phi\in[0,\pi/2]$. Different from geodesic ball, the umbilical support domain $\mathcal{P}_{\phi}$ is a non-compact domain in $\hh^{n+1}$ whose boundary is an {\it umbilical support hypersurface} $\partial\mathcal{P}_{\phi}$, which is given by the oblique plane as follows:
\begin{equation}\label{equdistbdy}
\partial\mathcal{P}_{\phi}:=\{x\in\mathbb{R}^{n+1}_{+}:\cos\phi\, (x_{n+1}-c)+\sin\phi\, x_{1}=0\}.
\end{equation}
By choosing $\bar N=-(\sin\phi,0,\cdots,0, \cos\phi)x_{n+1}$, all principal curvatures of the umbilical support hypersurface are $\kappa=\cos\phi\in[0,1]$. See Figure 1 below.
\begin{figure}[H]
	\centering
	\includegraphics[height=7cm,width=12cm]{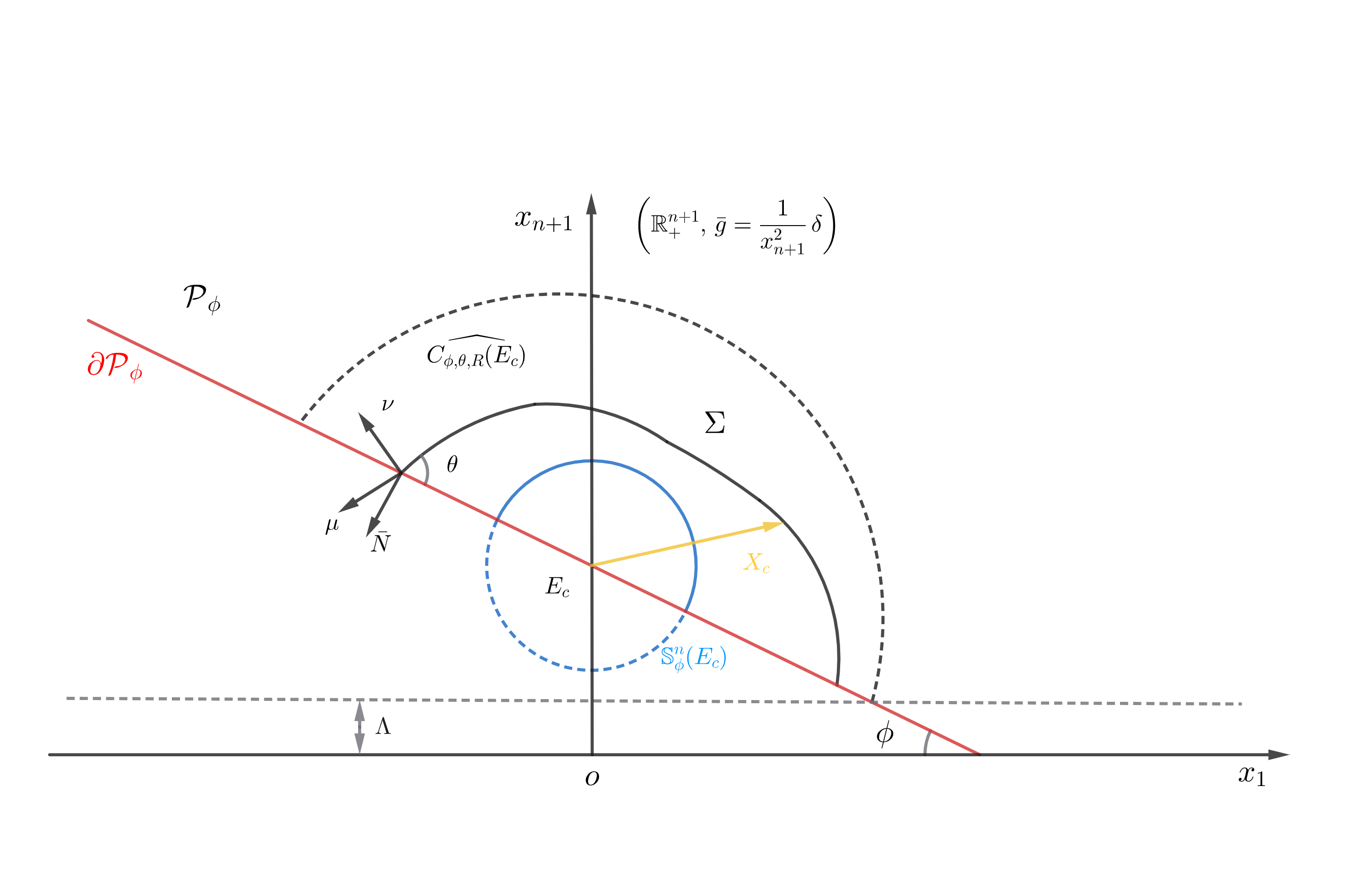}
	\caption{Hypersurface $\Sigma$ with $\theta$-capillary boundary in the umbilical support domain $\mathcal{P}_{\phi}$ in $\mathbb{H}^{n+1}$.}
\end{figure}
\begin{definition}\label{defi}
For $\theta\in(0,\pi)$, $\Sigma$ is said to be a hypersurface in $\mathcal{P}_{\phi}$ with $\theta$-capillary boundary if $\Sigma$ meets $\partial\mathcal{P}_{\phi}$ at a constant angle $\theta$, that is,
\begin{equation}\label{angle}
  \bar{g}(\bar{N},\nu)=-\cos\theta \quad \text{along}\quad \partial\Sigma,
\end{equation}
where $\nu$ is the outward unit normal vector of $\Sigma$. In particular, if $\theta=\frac{\pi}{2}$, we call $\Sigma$ is free boundary hypersurface.
\end{definition}

Now we consider a locally constraint Guan-Li type mean curvature flow with $\theta$-capillary boundary in an umbilical support domain. For any $c\in\mathbb{R}_{+}$, we denote
  \begin{equation}\label{cfkill2-1}
     E_{c}:=c\cdot E_{n+1},\quad X_{c}:=x-E_{c},\quad V_{n+1}:=\frac{1}{x_{n+1}}
  \end{equation}
  and
  \begin{equation}\label{cfkill2-1-x}
x_{\phi}:=\cos\phi\,x+c\sin\phi\, E_{1}, \quad X_{\phi}:=\cos\phi\,x_{\phi}-E_{c},
  \end{equation}
where $E_{1}=(1,0,\cdots,0)$ and $E_{n+1}=(0,\cdots,0,1)$.

Let $\{\Sigma_{t}\}_{t \in[0, T)}$ be a family of hypersurfaces with boundary $\partial\Sigma_{t}$ in $\mathcal{P}_{\phi}$ given by a family of isometric embeddings $x(\cdot, t): M \rightarrow {\mathcal{P}_{\phi}}$ from a compact manifold $M$ with boundary $\partial M$, such that
\begin{equation}\label{flowsss}
  \operatorname{int}\left(\Sigma_{t}\right)=x(\operatorname{int}(M), t) \subset \mathcal{P}_{\phi}, \quad \partial \Sigma_{t}=x(\partial M, t) \subset \partial\mathcal{P}_{\phi} .
\end{equation}
Let $x(\cdot, t)$ satisfy
\begin{equation}\label{mainflow}
\begin{cases}{}
(\partial_{t} x)^{\perp}=f \nu & \text { in } M \times[0, T), \\
\bar{g}(\nu, \bar{N} \circ x)=-\cos\theta & \text { on } \partial M \times[0, T),\\
x(\cdot,0)=x_{0}& \text { in } M.
\end{cases}
\end{equation}
Here
\begin{equation}\label{ffff}
f:=n cV_{n+1}-n\cos\theta\bar{g}({x}_{\phi},\nu)-H \bar{g}\left(X_{c}, \nu\right).
\end{equation}

\begin{definition}\label{starshaped}
A hypersurface $\Sigma \subset \mathcal{P}_{\phi}$ is called star-shaped hypersurface with respect to $E_{c}$ if $\bar{g}\left(X_{c}, \nu\right)>0$ along $\Sigma$.
\end{definition}

\begin{definition}\label{defi-umbilical}
For $\theta \in(0, \pi)$ and $r \in(0, \infty)$, we define an umbilical cap and its enclosed domain by
\begin{equation}\label{model1}
{{C}_{\phi,\theta, r}(E_{c})}=\{x\in\mathbb{R}^{n+1}_{+}:\ |x-(E_{c}-r\cos\theta {E}_{\phi})|= r\}\cap\mathcal{P}_{\phi}
\end{equation}
and
\begin{equation}\label{qaaq}
\widehat{{C}_{\phi,\theta, r}(E_{c})}=\{x\in\mathbb{R}^{n+1}_{+}:\ |x-(E_{c}-r\cos\theta {E}_{\phi})|\leq r\}\cap\mathcal{P}_{\phi},
\end{equation}
where ${E}_{\phi}=\sin\phi\, E_{1}+\cos\phi\,E_{n+1}$.
\end{definition}
\begin{remark}
Here $C_{\phi,\theta, r}(E_{c})$ is an umbilical hypersurface around the vector field $E_{c}$ with principal curvature $\kappa=\frac{c}{r}-\cos\phi\cos\theta$, which is a standard model example of properly embedded hypersurfaces with $\theta$-capillary boundary in $\mathcal{P}_{\phi}$ {\rm(c.f. \cite[Chapter 10]{RAF3})}.
\end{remark}

\begin{prop}\label{propsjjjsj}
Along $C_{\phi,\theta, r}(E_{c})$ we have
\begin{equation}\label{Cr}
  \left(cV_{n+1}-\cos\theta \bar{g}({x}_{\phi},\nu)\right)=\kappa\,\bar{g}(x-E_{c}, \nu),
\end{equation}
where $\kappa$ is the principal curvature of $C_{\phi,\theta, r}(E_{c})$.
\end{prop}
\begin{proof}
From Definition \ref{defi-umbilical}, we know that the outer unit normal vector of $C_{\phi, \theta, r}(E_{c})$ is
\begin{equation}\label{normal-1}
  \nu=x_{n+1}\cdot\frac{x-(E_{c}-r\cos\theta {E}_{\phi})}{r}.
\end{equation}
It follows that
\begin{eqnarray}
&&\left(cV_{n+1}-\cos\theta \bar{g}({x}_{\phi},\nu)\right)\\
&=&\frac{c}{x_{n+1}}-\cos\theta \bar{g}\left(\cos\phi\, x+c({E}_{\phi}-\cos\phi\,E_{n+1}),\nu\right)\nonumber\\
&=&\frac{c}{x_{n+1}}-\cos\theta \left(\cos\phi\,\frac{r}{x_{n+1}}+(c-r\cos\theta\cos\phi)\bar{g}({E}_{\phi},\nu)\right)\nonumber\\
&=&\left(\frac{c}{r}-\cos\phi\cos\theta\right)\left(\frac{r}{x_{n+1}}-r\cos\theta \bar{g}({E}_{\phi},\nu)\right)\nonumber\\
&=&\kappa \bar{g}(x-E_{c},\nu)\nonumber
\end{eqnarray}
\end{proof}
\noindent We now define a constant $\Lambda$ by
\begin{equation}\label{coord}
\Lambda=
\begin{cases}{}
c-R\sin\phi\sin\theta, \,\,\,\qquad\quad\text{if}\quad \theta\in(0,\pi-\phi),\\
c-R(1+\cos\phi\cos\theta),\quad\text{if}\quad\theta\in[\pi-\phi,\pi).
\end{cases}
\end{equation}
Thus we can directly check that $C_{\phi,\theta, R}(E_{c})$ is compact hypersurface in $\mathcal{P}_{\phi}$ if and only if $\Lambda>0$.

Our main result in this paper is the following theorem.
\begin{theorem}\label{mainthm}
Let $x_{0}: \Sigma\rightarrow \mathcal{P}_{\phi}$  be a star-shaped hypersurface with $\theta$-capillary boundary in $\mathbb{H}^{n+1}$. Assume that
\begin{itemize}
  \item [(i)] there exists an umbilical cap ${C_{\phi,\theta, R}(E_{c})}$ such that $\Sigma\subseteq\widehat{C_{\phi,\theta, R}(E_{c})}$ with $\Lambda>\frac{c(n-1)}{4n}$.

  \item [(ii)]the contact angle $\theta$ satisfies $|\cos\theta|<\frac{4n\Lambda-c(n-1)}{4n\Lambda+c(n-1)}$.
\end{itemize}
Then the flow \eqref{mainflow} exists for $t \in[0, \infty)$ with uniform $C^{\infty}$-estimates. Moreover, $x(\cdot, t)$ converges in the $C^{\infty}$ topology as $t \rightarrow \infty$ to an umbilical cap around the vector $E_{c}$ whose enclosed volume is the same as that of $x_{0}$.
\end{theorem}

\

\

\begin{remark}\

\begin{itemize}
 \item [(a)]The above theorem reduces to the main results of Chai-Chen \cite{CC} and Guo \cite{Guo} if $\phi=\pi/2$ and $\phi=0$ respectively. For $\phi=0$, we can remove the assumption (i) in Theorem \ref{mainthm} since $\Lambda\equiv c$.

 \item [(b)]The hypothesis of $|\cos\theta|<\frac{4n\Lambda-c(n-1)}{4n\Lambda+c(n-1)}$ is a technique reason as in \cite{MW,WW} when we deal with the uniform gradient
estimates to the flow \eqref{mainflow}, see Section \ref{sec3} in detail. Moreover, by the definition $\Lambda$ in \eqref{coord}, the above contact angle hypothesis $(ii)$ is equivalent to
\begin{equation*}\label{coord-7083}
\begin{cases}{}
|\cos\theta|<\frac{3n+1-4nc^{-1}R\sin\phi\sin\theta}{5n-1-4nc^{-1}R\sin\phi\sin\theta},\qquad\quad\text{if}\quad \theta\in(0,\pi-\phi),\\
|\cos\theta|<\frac{3n+1-4nc^{-1}R(1+\cos\phi\cos\theta)}{5n-1-4nc^{-1}R(1+\cos\phi\cos\theta)},\,\,\quad\text{if}\quad\theta\in[\pi-\phi,\pi).
\end{cases}
\end{equation*}

  \item [(c)]The above umbilical cap in $\hh^{n+1}$ could be a piece of a totally geodesic hyperplane, an equidistant hypersurface, a horosphere or a geodesic sphere.
\end{itemize}
\end{remark}
In particular, when the contact angle $\theta$ is $\pi/2$, we have
\begin{corollary}\label{freebdythm}
Let $x_{0}: \Sigma \rightarrow \mathcal{P}_{\phi}$ be a star-shaped hypersurface with free boundary in $\mathbb{H}^{n+1}$. Assume there is an umbilical cap ${C_{\phi,\theta, R}(E_{c})}$ such that $\Sigma\subseteq\widehat{C_{\phi,\theta, R}(E_{c})}$ with $\Lambda>\frac{c(n-1)}{4n}$. Then the flow \eqref{mainflow} exists for $t \in[0, \infty)$ with uniform $C^{\infty}$-estimates. Moreover, $x(\cdot, t)$ converges in the $C^{\infty}$ topology as $t \rightarrow \infty$ to an umbilical cap around $E_{c}$ whose enclosed volume is the same as that of $x_{0}$.
\end{corollary}
As an application, we get an isoperimetric type theorem for starshaped hypersurfaces with $\theta$-capillary boundary in $\mathcal{P}_{\phi}$.
\begin{theorem}\label{corollay222} Let $\Sigma$ be a star-shaped hypersurface with $\theta$-capillary boundary such that fixed volume of the enclosed domain in $\mathcal{P}_{\phi}$. Then the umbilical hypersurface is the energy minimizer provided that
\begin{itemize}
  \item [(i)] $\Sigma$ is contained in a bounded domain $\widehat{C_{\phi,\theta, R}(E_{c})}$ with $\Lambda>\frac{c(n-1)}{4n}$.

  \item [(ii)]the contact angle $\theta$ satisfies $|\cos\theta|<\frac{4n\Lambda-c(n-1)}{4n\Lambda+c(n-1)}$.
\end{itemize}
\end{theorem}
\begin{proof} Let $\Sigma_{t}$ be a flow hypersurface for the initial hypersurface $\Sigma$ along flow \eqref{mainflow}. Denote $\Omega_{t}$ to be a bounded domain enclosed by $\Sigma_{t}$ and $\mathcal{P}_{\phi}$.
From the first variation of the enclosed volume functional $\operatorname{Vol}\left(\Omega_{t}\right)$ and the energy functional $\mathcal{E}(t):={Area}(\Sigma_{t})-\cos\theta\, Wet(\Sigma_{t})$, see e.g \cite{RS, WX2}, we apply the Minkowski-type formula \eqref{mink-zero-3} below to get
\begin{equation}\label{zasqq}
\frac{d}{d t} \operatorname{Vol}\left(\Omega_{t}\right)=\int_{\Sigma_{t}} f \,d A_{t}=0
\end{equation}
and
\begin{eqnarray}\label{energy-1}
\frac{d}{d t} \mathcal{E}(t)&=&\int_{\Sigma_{t}} \left(\frac{nc}{x_{n+1}}-n\cos\theta \bar{g}(x_{\phi},\nu)-H\bar{g}(X_{c},\nu) \right)H d A_{t} \\
&=&-\frac{1}{n-1} \int_{\Sigma_{t}} \sum_{1 \leq i<j \leq n}\left(\kappa_{i}-\kappa_{j}\right)^{2} \bar{g}\left(X_{c}, \nu\right) d A_{t}\leq0, \nonumber
\end{eqnarray}
where $\{\kappa_{i}\}_{i=1}^{n}$ are the principal curvatures of $\Sigma_{t}$. That is, along the flow \eqref{mainflow}, $\Omega_{t}$ has fixed volume while its energy is monotone decreasing. Hence Theorem \ref{corollay222} holds from Theorem \ref{mainthm}.
\end{proof}

This paper is organized as follows: In Section \ref{sec1.5} we collect some facts of Killing and conformal Killing vector fields in hyperbolic space. In Section \ref{sec2} we reduce the Guan-Li type flow \eqref{mainflow} to scalar parabolic equation over a spherical cap $\mathbb{S}^{n}_{\phi}(E_{c})$ in the hyperbolic space. In Section \ref{sec3} we get the uniform a priori estimates of flow \eqref{mainflow} and prove Theorem \ref{mainthm}.

\section{Preliminaries}\label{sec1.5}
In this section, we recall some basic properties about Killing and conformal Killing vector fields in hyperbolic space, which will be used to derive the a priori
estimates later.

We denote $x$ to be the position vector and $\bar{\nabla}$ to be the Levi-Civita connection in $\hh^{n+1}$. Let $\{E_i\}_{i=1}^{n+1}$ be the canonical basis of $\rr^{n+1}$.
We use $\<\cdot ,\cdot\>$ and $\bar g$ to denote the inner product of $\rr^{n+1}$ and $\hh^{n+1}$ respectively,  $D$ and $\bar \nabla$ to denote the Levi-Civita connection of $\rr^{n+1}$ and $\hh^{n+1}$ respectively.  Let $\bar E_i = x_{n+1} E_i$ be an orthonormal basis of $\hh^{n+1}$.
The relationship of $\bar{\nabla}$ and $D$ is given by
\begin{equation}\label{YZ}
  \bar{\nabla}_{Y}Z=D_{Y}Z-Y(\ln x_{n+1})Z-Z(\ln x_{n+1})Y+\langle Y,Z\rangle D(\ln x_{n+1}).
\end{equation}
It follows that
\begin{eqnarray}  \label{a1}
\bar \n_Y x &=& -\bar g (Y, \bar E_{n+1})x + \bar g (Y, x ) \bar E_{n+1},\label{a2} \\
\bar \n_Y  E_\a &=& -\bar g (Y, \bar E_{n+1}) E_\a + \bar g (Y, \bar E_\a) E_{n+1}, \quad \forall \a=1,2, \cdots, n, \label{a3}\\
\bar \n_Y E_{n+1}  &=& - \frac 1{x_{n+1}} Y,
\end{eqnarray}
for any vector $Y$ in $\hh^{n+1}$.

\begin{prop}[{\rm \cite[Proposition 2.3]{GWX}}]\label{lem2.1} \

$(i)$ The vector fields  $x$ and $\{E_\alpha\}_{\alpha=1}^{n}$ are Killing vector fields in $\hh^{n+1}$, i.e,
\begin{eqnarray}\label{xKilling}
\frac12\big( \bar g (\bar \n_i x, E_j) + \bar g (\bar \n_j x, E_i)
 ) =\frac12\big( \bar g( \bar \n_i E_{\alpha}, E_j)+
 \bar g( \bar \n_j E_{\alpha}, E_i)
 \big)=0.
\end{eqnarray}

$({ii})$\,$E_{n+1}$ is a conformal Killing vector field in $\hh^{n+1}$, i.e,
\begin{eqnarray}\label{En-Killing}
\frac12\big (\bar g( \bar \n_i E_{n+1}, E_j)+
\bar g( \bar \n_j E_{n+1}, E_i)
\big)= -V_{n+1}\bar{g}_{ij}.
\end{eqnarray}
Here $\bar \n_i = \bar \n _{E_i}$ and $\bar g_{ij}= \bar g(E_i, E_j)$.
\end{prop}
As a consequence we get the following important properties about $X_{c}$ and $X_{\phi}$, which will be used to prove the Minkowski-type formula with $\theta$-capillary boundary in $\mathcal{P}_{\phi}$ later.
\begin{corollary}\label{xaa}\ 

$(i)$\,$X_{c}$ and $X_{\phi}$ are conformal Killing vector fields, namely
\begin{eqnarray}\label{XXaeq1}
\frac12\big[\bar \n_i (X_{c})_j+ \bar \n_j (X_{c})_i\big]=\frac12\big[\bar \n_i (X_{\phi})_j+ \bar \n_j (X_{\phi})_i\big]=cV_{n+1}\bar{g}_{ij}.
\end{eqnarray}

$ ({ii})$ $X _{c}\mid_{\partial\mathcal{P}_{\phi}}$ and $X_{\phi}\mid_{\partial\mathcal{P}_{\phi}}$ are tangential vector fields on $\partial\mathcal{P}_{\phi}$, i.e.,
\begin{eqnarray}\label{XXaeq2}
\bar{g}(X_{c}, \bar{N})=\bar{g}(X_{\phi}, \bar{N})=0 \quad\text{\rm on}\,\,\partial\mathcal{P}_{\phi}.
\end{eqnarray}
\end{corollary}
\begin{proof}
The properties of $X_{c}$ have been proved in \cite[Proposition 2.2]{GX2}. We only check $X_{\phi}$ case. The $ ({i})$ is from Proposition \ref{lem2.1} above and the $ ({ii})$ is from \eqref{equdistbdy} and \eqref{cfkill2-1-x} directly.
\end{proof}
\begin{prop}[{\rm \cite[Proposition 2.4]{GX2}}]\label{xaa2} \, $V_{n+1}$ satisfies the following properties:
\
\begin{eqnarray}\label{va2}
  \bar{\n}^2 V_{n+1}&=& V_{n+1}  \bar{g } \,\,\,\,\,\quad\quad\quad\text{in}\,\, \hh^{n+1},\label{Vn}\\
\partial_{\bar{N}}V_{n+1}&=& \cos\phi V_{n+1} \quad \quad\,\,\text{on}\,\, \partial\mathcal{P}_{\phi}.\label{cur}
\end{eqnarray}
\end{prop}

\

Let $\kappa=\left(\kappa_1, \cdots, \kappa_n\right)$ be the vector of principal curvatures of $\Sigma$. The $r$-th normalized mean curvature for any $1\leq r\leq n$ is defined by
\begin{equation*}
H_{r}:=\binom{n}{r}^{-1}\sigma_r=\binom{n}{r}^{-1}\sum_{1 \leq i_1<\ldots<i_r \leq n} \kappa_{i_1} \cdots \kappa_{i_r}, \quad \text{where}\,\,\, \binom{n}{r}=\frac{n!}{r!(n-r)!}.
\end{equation*}
It is convenient to set $\sigma_0(\kappa)=1$ and $\sigma_r(\kappa)=0$ for $r>n$.

The Newton tensors are inductively defined to be
\begin{equation}\label{Pr}
 P_{0}=I\quad \text{and} \quad P_{r}=\sigma_{r}I-P_{r-1}h.
\end{equation}
The following is a collection of basic properties about the Newton tensors.

\begin{lemma}[\cite{Guan}]\label{Pr-prop} For any $0\leq r\leq n-1$, we have
\begin{itemize}
 \item [(1)]$P_{r}$ is divergence-free, i.e. $\sum_{j}(P^{ij}_{r})_{,j}=0$;
\item [(2)]${\rm tr}(P_{r})=\sum_{i=1}^{n}P_{r}^{ii}=(n-r)\sigma_{r}$;
\item [(3)]${\rm tr}(P_{r}h)=\sum_{i,j=1}^{n}P_{r}^{ij}h_{ij}=(r+1)\sigma_{r+1}$;
\item [(4)]${\rm tr} (P_rh^{2})=\sum_{i,j,k=1}^{n}P_{r}^{ij}h_{i}^{k}h_{kj}=\sigma_{1}\sigma_{r+1}-(r+2)\sigma_{r+2}$.
\end{itemize}
\end{lemma}
Utilizing the properties of $X_{c}$ in Proposition \ref{xaa}, Chen-Pyo \cite{CP} proved a Minkowski-type formula for hypersurface with $\theta$-capillary boundary in hyperbolic space as follows
\begin{theorem}[{\rm \cite[Proposition 4]{CP}}]\label{CChen}
For $\phi\in[0,\pi/2)$. Let $x:\Sigma\to \mathcal{P}_{\phi}$ be an immersed compact hypersurface whose boundary $\partial\Sigma$ intersects $\partial{\mathcal{P}_{\phi}}$ at a constant contact angle $\th \in (0, \pi)$. Then
\begin{equation}\label{CC-mink-zero}
  \int_\Sigma\left[\left(cV_{n+1}-\frac{\cos\theta}{\cos\phi}\bar{g}({x},\nu) \right)H_{r}-\bar{g}(X_{c}, \nu) H_{r+1}\right]dA=0, \quad \text{for any}\,\,\,0\leq r\leq n-1,
\end{equation}
where ${x}$ is position vector field and $H_{r}$ is the $r$-th normalized mean curvature of $\Sigma$.
\end{theorem}
In the following we will derive two new Minkowski-type formulae for $\theta$-capillary hypersurface in $\mathcal{P}_{\phi}$, which is different from formula \eqref{CC-mink-zero}.
\begin{theorem}\label{thmMink-2}
Let $x: \Sigma\to \mathcal{P}_{\phi}$ be an immersed compact hypersurface  whose boundary intersects $\partial{\mathcal{P}_{\phi}}$ at a constant contact angle $\th \in (0, \pi)$. Then
\begin{equation}\label{CC-mink-zero-2}
  \int_\Sigma\left[\left(cV_{n+1}-\cos\theta\bar{g}({x}_{\phi},\nu) \right)H_{r}-\bar{g}(X_{\phi}, \nu) H_{r+1}\right]dA=0, \quad \text{for any}\,\,\,0\leq r\leq n-1,
\end{equation}
where ${x}_{\phi}$ and $X_{\phi}$ are given by \eqref{cfkill2-1-x}.
\end{theorem}
\begin{proof}
Let $\{e_i\}_{i=1}^n$ be an orthonormal basis of $\Sigma$. We consider a vector ${X}_{\phi}^{T}$ on $\Sigma$ given by
\begin{equation}
  {X}_{\phi}^{T}:={X}_{\phi}-\bar{g}({X}_{\phi},\nu)\nu=\sum_{i=1}^{n}({X}_{\phi}^{T})^{i}e_{i}.
\end{equation}
From \eqref{XXaeq1} and Lemma \ref{Pr-prop} we have
\begin{eqnarray}
\div_{\Sigma}(P_{r}\circ{X}_{\phi}^{T})&=&P^{ij}_{r}\bar{g}(\bar{\nabla}_{e_{i}}{X}_{\phi}^{T},e_{j})\label{PrX}\\
&=&P^{ij}_{r}\bar{g}(\bar{\nabla}_{e_{i}}{X}_{\phi},e_{j})-P^{ij}_{r}h_{ij}\bar{g}({X}_{\phi},\nu)\nonumber\\
&=&ctr(P_{r})V_{n+1}-tr(P_{r}h)\bar{g}({X}_{\phi},\nu)\nonumber\\
&=&c(n-r)\sigma_{r}V_{n+1}-(r+1)\sigma_{r+1}\bar{g}({X}_{\phi},\nu).\nonumber
\end{eqnarray}
Next we consider a vector field $Z$ on $\Sigma$ as follows:
\begin{equation*}\label{zn}
  Z:=\nabla_{\nu}{x}_{\phi}=\bar{g}({x}_{\phi},\nu)  \bar{E}_{n+1}-\bar{g}(\bar{E}_{n+1},\nu){x}_{\phi}.
\end{equation*}
Claim that
\begin{equation}\label{diver2}
\div_{\Sigma}(P_{r}\circ Z^{T})=-(n-r)\sigma_{r}\bar{g}({x}_{\phi},\nu).
\end{equation}
We first see that $Z$ is tangential, i.e, $\bar g (Z, \nu)=0$, which implies $ \div_{\Sigma}(P_{r}\circ Z^{T})=\div_{\Sigma}(P_{r}\circ Z)$.

By constant sectional curvature of $\hh^{n+1}$ being $-1$, we imply
	\begin{eqnarray*}
&&\bar{g}(\bar{\nabla}_{e_{i}}(\bar{\nabla}_{\nu}{x}_{\phi}), e_{j})\\
	&=&\bar g(\bar \n_{\nu} (\bar \n_{e_i} {x}_{\phi}), e_j)-\bar g(\bar \n_{[\nu, e_i]}{x}_{\phi}, e_j)- \bar g(\bar R(\nu, e_i){x}_{\phi}, e_j)\nonumber
	\\&=&\bar \n_{\nu}(\bar g(\bar \n_{e_i} {x}_{\phi}, e_j))-\bar g(\bar \n_{e_i} {x}_{\phi},  \bar \n_{\nu} e_j)-\bar g(\bar \n_{[\nu, e_i]} {x}_{\phi}, e_j)-\delta_{ij}\bar g({x}_{\phi}, \nu)\nonumber
	\\&=&\bar \n_{\nu}(\bar g(\bar \n_{e_i} {x}_{\phi}, e_j))-\bar g(\bar \n_{e_i} {x}_{\phi},  \bar \n_{e_j}\nu+[\nu, e_j])-\bar g(\bar \n_{[\nu, e_i]} {x}_{\phi}, e_j)-\delta_{ij}\bar g({x}_{\phi}, \nu)\nonumber
	\\&=&\bar \n_{\nu}(\bar g(\bar \n_{e_i} {x}_{\phi}, e_j))-h_{jk}\bar g(\bar{\nabla}_{e_{i}}{x}_{\phi}, e_{k})-\bar g(\bar \n_{e_i} {x}_{\phi},[\nu, e_j])-\bar g(\bar \n_{[\nu, e_i]}{x}_{\phi}, e_j)-\delta_{ij}\bar{g}({x}_{\phi},\nu).\nonumber
	\end{eqnarray*}
Since ${x}_{\phi}$ is Killing vector field by \eqref{xKilling} and $P_{r}^{ij}h_{jk}=P_{r}^{kj}h_{ji}$ by \eqref{Pr}, we get
	\begin{eqnarray}\label{xmu3o9i}
P_{r}^{ij}\bar{g}(\bar{\nabla}_{e_{i}}Z, e_{j})&=&-P_{r}^{ij}h_{jk}\bar g(\bar{\nabla}_{e_{i}}{x}_{\phi}, e_{k})-P_{r}^{ij}\mathcal{L}_{{x}_{\phi}}\bar{g}([\nu,e_{i}],e_{j})-tr(P_{r})\bar{g}({x}_{\phi},\nu)\\
&=&-(n-r)\sigma_{r}\bar{g}({x}_{\phi},\nu).\nonumber
	\end{eqnarray}
On the other hand, along $\partial\Sigma\subset\mathcal{P}_{\phi}$, we see that
\begin{equation}\label{Nbar234}
  \bar{N}=\sin\theta\,\mu-\cos\theta\,\nu=-\sin\phi\,\bar{E}_{1}-\cos\phi\,\bar{E}_{n+1}.
\end{equation}
It yields that
\begin{eqnarray}
\bar{g}({X}_{\phi}+\cos\theta Z,\mu)&=&{\csc\theta}\bar{g}({X}_{\phi}+\cos\theta Z,(\bar{N}+\cos\theta\nu))\label{bdy-yy}\\
&=&\cot\theta(\bar{g}({X}_{\phi},\nu)+\bar{g}(Z,\bar{N}))\nonumber\\
&=&\cot\theta(\bar{g}({X}_{\phi},\nu)-\cos\phi\bar{g}({x}_{\phi},\nu)+\bar{g}(cE_{n+1},\nu))\nonumber\\
&=&0,\nonumber
\end{eqnarray}
where we used \eqref{XXaeq2} and the definition of ${X}_{\phi}$ from \eqref{cfkill2-1-x}. By integration by parts we obtain
\begin{eqnarray}
\int_{\Sigma}\div_{\Sigma}[P_{r}\circ({X}_{\phi}+\cos\theta Z)^{T}]dA&=&\int_{\partial\Sigma}P_{r}({X}_{\phi}+\cos\theta Z,\mu)ds\label{Pr-bdy}\\
&=&\int_{\partial\Sigma}P^{\mu\mu}_{r}\bar{g}({X}_{\phi}+\cos\theta Z,\mu)ds\nonumber\\
&=&0.\nonumber
\end{eqnarray}
Here we used the fact that $\mu$ is principal direction of $\partial\Sigma$ in $\Sigma$ by \eqref{principal-direc} below. Combining \eqref{PrX}-\eqref{diver2} and \eqref{Pr-bdy}, we finish the proof.
\end{proof}
\begin{theorem}\label{thmMink-3}
Let $x:\Sigma\to \mathcal{P}_{\phi}$ be an immersed compact hypersurface whose boundary intersects $\partial{\mathcal{P}_{\phi}}$ at a constant contact angle $\th \in (0, \pi)$. Then
\begin{equation}\label{mink-zero-3}
  \int_\Sigma\left[\left(cV_{n+1}-\cos\theta\bar{g}({x}_{\phi},\nu) \right)H_{r}-\bar{g}(X_{c}, \nu) H_{r+1}\right]dA=0, \quad \text{for any}\,\,\,0\leq r\leq n-1,
\end{equation}
where $X_{c}$ and ${x}_{\phi}$ are given by \eqref{cfkill2-1} and \eqref{cfkill2-1-x}.
\end{theorem}
\begin{proof} Since the formula \eqref{mink-zero-3} above has already been proved by Chai-Chen in \cite[Proposition 2]{CC} when $\phi=\pi/2$. In what follows, we assume that $\phi\in[0,\pi/2)$.
Let $\Omega$ be a bounded domain enclosed by $\Sigma$ and $\mathcal{P}_{\phi}$. Denote $Y:=\sin\phi\,x-\cos\phi\,E_{1}$ be a Killing vector field in $\mathbb{H}^{n+1}$ by \eqref{xKilling}. Thus
\begin{equation}\label{Y-Killing}
  \int_{\Sigma}\bar{g}(Y,\nu)dA=\int_{\Omega}\div_{\Omega}Yd\Omega-\int_{\partial\Omega\cap \partial\mathcal{P}_{\phi}}\bar{g}(Y,\bar{N})dA=0,
\end{equation}
where we used $\bar{g}(Y,\bar{N})=0$ on $\partial\mathcal{P}_{\phi}$.

Combining \eqref{CC-mink-zero} and \eqref{CC-mink-zero-2}, we obtain
\begin{equation}\label{CC-mink-11}
  \int_{\Sigma}(\cos\theta\,H_{r}+\cos\phi\, H_{r+1})\bar{g}(Y,\nu)dA=0, \quad \text{for any}\,\,\,0\leq r\leq n-1.
\end{equation}
Therefore, from \eqref{Y-Killing} and \eqref{CC-mink-11} we have
\begin{equation}\label{Y-Killing-Hr}
  \int_{\Sigma}H_{r+1}\bar{g}(Y,\nu)dA=0, \quad \text{for any}\,\,\,0\leq r\leq n-1.
\end{equation}
Inserting \eqref{Y-Killing-Hr} into \eqref{CC-mink-zero-2}, we complete the proof.
\end{proof}

The following proposition is an elementary fact when $\Sigma$ is an immersed hypersurface with capillary boundary supported on any umbilical hypersurface in the hyperbolic space $\mathbb{H}^{n+1}$.
 \begin{prop}[{\rm \cite[Proposition 2.1]{WX2}}]\label{Principle} Assume  $\p B$ is totally umbilical hypersurface in $\mathbb{H}^{n+1}$. Let $\Sigma$ be an immersed hypersurface in $\mathbb{H}^{n+1}$ whose boundary $\partial\Sigma$ intersects $\partial B$ at a constant angle $\theta\in(0,\pi)$. Then $\mu$ is a principal direction of $\p \Sigma$ in $\Sigma$. Namely, $h(e, \mu)=0$ for any $e\in T(\p \Sigma)$. In particular, for any $0\leq r\leq n-1$,
 \begin{equation}\label{principal-direc}
   P_{r}(e,\mu)=0 \quad\forall e\in T(\p \Sigma).
 \end{equation}
\end{prop}

\

\section{Scalar flow }\label{sec2}
In this section, we will reduce the flow \eqref{mainflow} to a scalar flow if the initial hypersurface is star-shaped. Under the upper half-space model \eqref{half-space}, we let
\begin{equation*}\label{SEn}
  \mathbb{S}^{n}_{\phi}(E_{c}):=\{x\in\mathbb{R}_{+}^{n+1}\mid|x-E_{c}|=1\}\cap\mathcal{P}_{\phi}
\end{equation*}
and $\mathbb{S}^{n-1}(E_{c}):=\partial\mathbb{S}^{n}_{\phi}(E_{c})$. We use the polar coordinate $(\rho, \beta,\gamma,\xi) \in[0,+\infty) \times\left[0, \frac{\pi}{2}\right] \times [0,2\pi]\times \mathbb{S}^{n-2}$, where $\xi$ is the spherical coordinate on $\mathbb{S}^{n-2}$ and
\begin{equation}\label{coord}
\begin{cases}{}
\rho^{2}=x^{2}_{1}+|x'|^{2}+(x_{n+1}-c)^{2}, \\
x_{1}=\rho(\sin\phi\cos\beta-\cos\phi\sin\beta\cos\gamma),\\
|x'|=\rho\sin\beta\sin\gamma,\\
x_{n+1}=\rho(\cos\phi\cos\beta+\sin\phi\sin\beta\cos\gamma)+c.
\end{cases}
\end{equation}
Thus it implies that the standard Euclidean metric has the following expression
\begin{equation}\label{metric}
  \delta_{\mathbb{R}^{n+1}_{+}}=d\rho^{2}+\rho^{2}g_{\mathbb{S}^{n}_{\phi}(E_{c})}=d\rho^{2}+\rho^{2}d\beta^{2}+\rho^{2}\sin^{2}\beta d\gamma^{2}+\rho^{2}\sin^{2}\beta\sin^{2}\gamma\sigma_{\mathbb{S}^{n-2}},
\end{equation}
where $\sigma_{\mathbb{S}^{n-2}}$ is the standard spherical metric on $\mathbb{S}^{n-2}$.

Recall that hypersurface $\Sigma \subset\left(\mathcal{P}_{\phi}, \bar{g}\right)$ is called star-shaped with respect to $E_{c}$ if $\bar{g}(X_{c}, \nu)>0$ on $\Sigma$. It means that we can rewrite $\bar{\Sigma}$ as a radial graph over $\bar{\mathbb{S}}_{\phi}^{n}(E_{c})$ by
\begin{equation}\label{graph}
 X_{c}=x-E_{c}=\rho(z)z=\rho(\beta,\gamma,\xi)z,\quad z:=(\beta,\gamma,\xi)\in\mathbb{S}^{n}_{\phi}(E_{c}).
\end{equation}
Under the above polar coordinates, we imply that
\begin{eqnarray}\label{E1}
E_{1}&=&\frac{\partial x_{1}}{\partial \rho}\partial_{\rho}+\frac{\partial x_{1}}{\partial \beta}\rho^{-2}\partial_{\beta}+\frac{\partial x_{1}}{\partial \gamma}\rho^{-2}\sin^{-2}\beta\partial_{\gamma}\\
  &=&(\sin\phi\cos\beta-\cos\phi\sin\beta\cos\gamma)\partial_{\rho}\nonumber\\
  &&-\rho^{-1}(\sin\phi\sin\beta+\cos\phi\cos\beta\cos\gamma)\partial_{\beta}+\rho^{-1}\sin^{-1}\beta\cos\phi\sin\gamma\partial_{\gamma}\nonumber
\end{eqnarray}
and
\begin{eqnarray}\label{Ennn}
E_{n+1}&=&\frac{\partial x_{n+1}}{\partial \rho}\partial_{\rho}+\frac{\partial x_{n+1}}{\partial \beta}\rho^{-2}\partial_{\beta}+\frac{\partial x_{n+1}}{\partial \gamma}\rho^{-2}\sin^{-2}\beta\partial_{\gamma}\\
  &=&(\cos\phi\cos\beta+\sin\phi\sin\beta\cos\gamma)\partial_{\rho}\nonumber\\
  &&+\rho^{-1}(\sin\phi\cos\beta\cos\gamma-\cos\phi\sin\beta)\partial_{\beta}-\rho^{-1}\sin^{-1}\beta\sin\phi\sin\gamma\partial_{\gamma}.\nonumber
\end{eqnarray}
Thus we have
\begin{eqnarray}\label{Ndele}
\bar{N}_{\delta}:=-(\sin\phi\, E_{1}+\cos\phi\, E_{n+1})=-\cos\beta\partial_{\rho}+\rho^{-1}\sin\beta\partial_{\beta}.
\end{eqnarray}
and
\begin{eqnarray}\label{xti}
\qquad{x}_{\phi}=\cos\phi\, X_{c}-c\bar{N}_{\delta}=(\rho\,\cos\phi+c\cos\beta)\partial_{\rho}-c\rho^{-1}\sin\beta\partial_{\beta}.
\end{eqnarray}
Set $\omega:=-\log x_{n+1}=-\log[\rho(\cos\phi\cos\beta+\sin\phi\sin\beta\cos\gamma)+c]$ and $u:=\log\rho$ and $v:=\sqrt{1+|\nabla u|^{2}}$. It is basic fact that ${\nu}_{\delta}=\frac{\partial_{\rho}-\rho^{-1} \nabla u}{v}$ is the unit outward normal vector of ${\Sigma}$ in $\left(\mathbb{R}_{+}^{n+1}, \delta_{\mathbb{R}_{+}^{n+1}}\right).$ Then the capillary angle condition in \eqref{mainflow} gives us that
\begin{equation}\label{boundary1}
-\cos\theta=\bar{g}(\nu,\bar{N}\circ x)=-\langle{\nu}_{\delta},\bar{N}_{\delta}\rangle=\left\langle\frac{\partial_{\rho}-\rho^{-1} \nabla u}{v},\,\frac{1}{\rho}\partial_{\beta}\right\rangle=-\frac{1}{v}\nabla_{\beta}u,
\end{equation}
which means that
\begin{equation}\label{bd2}
  \nabla_{{\beta}} u=\cos \theta v \quad \text { on } \partial{\mathbb{S}}_{\phi}^{n}(E_{c}).
\end{equation}
By a straightforward computation as above, we have
\begin{eqnarray}\label{bd3-xphi}
\qquad\bar{g}(x_{\phi},\nu)&=&\frac{1}{x_{n+1}}\langle x_{\phi},\nu_{\delta}\rangle=\frac{1}{x_{n+1}}\left\langle(\rho\cos\phi+c\cos\beta)\partial_{\rho}-c\rho^{-1}\sin\beta\partial_{\beta},\frac{\partial_{\rho}-\rho^{-1} \nabla u}{v}\right\rangle\\
&=&\frac{1}{v}e^{\omega}(\rho\cos\phi+c\cos\beta+c\sin\beta\nabla_{\beta}u)\nonumber
\end{eqnarray}
and
\begin{eqnarray}\label{bd3}
\qquad\,\,\bar{g}(X_{c},\nu)=\bar{g}(x-E_{c},\nu)=\frac{1}{x_{n+1}}\left\langle x-E_{c},\nu_{\delta}\right\rangle=\frac{1}{x_{n+1}}\left\langle\rho\partial_{\rho},\frac{\partial_{\rho}-\rho^{-1} \nabla u}{v}\right\rangle=\frac{1}{v}\rho e^{\omega}
\end{eqnarray}
Recall that $e^{-\omega}=x_{n+1}=\rho(\cos\phi\cos\beta+\sin\phi\sin\beta\cos\gamma)+c$. Hence
\begin{eqnarray}\label{bd6}
D_{\nu_{\delta}}e^{-\omega}&=&\langle E_{n+1},\nu_{\delta}\rangle\\
&=&\frac{1}{v}(\cos\phi\cos\beta+\sin\phi\sin\beta\cos\gamma)\nonumber\\
&&+\frac{1}{v}[(\cos\phi\sin\beta-\sin\phi\cos\beta\cos\gamma)\nabla_{\beta}u+(\sin\phi\sin\beta\sin\gamma)\nabla_{\gamma}u]\nonumber
\end{eqnarray}

Let $H_{\delta}$ be a mean curvature with respect to ${\nu}_{\delta}$ of ${\Sigma}$ in $\left(\mathbb{R}_{+}^{n+1}, \delta_{\mathbb{R}_{+}^{n+1}}\right)$.  Then $H_{\delta}$ and $H$ have the following relations
\begin{eqnarray}
{H} &=&e^{-\omega}\left(H_{\delta}+n D_{{\nu}_{\delta}} \omega\right) \\
&=&e^{-\omega}\left(\frac{n}{\rho v}-\frac{1}{\rho v} \sum_{i, j=1}^{n}\left(\sigma^{i j}-\frac{u^{i} u^{j}}{v^{2}}\right) u_{i j}\right)-n D_{\nu_{\delta}} e^{-\omega}\nonumber \\
&=&-\frac{1}{\rho v e^{\omega}} \sum_{i, j=1}^{n}\left(\sigma^{i j}-\frac{u^{i} u^{j}}{v^{2}}\right) u_{i j}\nonumber\\
&&+\frac{nc}{\rho v}-\frac{n}{v}(\cos\phi\sin\beta-\sin\phi\cos\beta\cos\gamma)\nabla_{\beta}u-\frac{n}{v}\sin\phi\sin\beta\sin\gamma\nabla_{\gamma}u.\nonumber
\end{eqnarray}
 We know that the first equation in flow \eqref{mainflow} is reduced to the following scalar equation
\begin{equation}\label{scal}
  \frac{\partial\rho}{\partial t}=\frac{v}{e^{w}}f,
\end{equation}
where
\begin{eqnarray}
f&=&\frac{nc}{x_{n+1}}-n\cos\theta\bar{g}({x}_{\phi},\nu)-H \bar{g}\left(X_{c}, \nu\right)\\
&=&nce^{\omega}-\frac{n\cos\theta}{v}e^{\omega}(\rho\,\cos\phi+c\cos\beta+c\sin\beta\nabla_{\beta}u)\nonumber\\
&&+\frac{\rho e^{\omega}}{v}\left(\frac{1}{\rho v e^{\omega}} \sum_{i, j=1}^{n}\left(\sigma^{i j}-\frac{u^{i} u^{j}}{v^{2}}\right) u_{i j}
\right)\nonumber\\
&&-\frac{\rho e^{\omega}}{v}\left(\frac{nc}{\rho v}-\frac{n}{v}(\cos\phi\sin\beta-\sin\phi\cos\beta\cos\gamma)\nabla_{\beta}u-\frac{n}{v}\sin\phi\sin\beta\sin\gamma\nabla_{\gamma}u
\right).\nonumber
\end{eqnarray}
Note that $u=\log\rho$ and $v^{2}=1+|\nabla u|^{2}$. Hence \eqref{scal} is also equivalent to
\begin{eqnarray}\label{inter-flow}
\frac{\partial u}{\partial t}&=&\frac{v}{\rho e^{\omega}}f\\
&=&\frac{1}{\rho e^{\omega}v} \sum_{i, j=1}^{n}\left(\sigma^{i j}-\frac{u^{i} u^{j}}{v^{2}}\right) u_{i j}+\frac{nc}{\rho v}|\nabla u|^{2}\nonumber\\
&&+\frac{n}{v}(\cos\phi\sin\beta-\sin\phi\cos\beta\cos\gamma)\nabla_{\beta}u\nonumber\\
&&-\frac{n\cos\theta}{\rho}(\rho\,\cos\phi+c\cos\beta+c\sin\beta\nabla_{\beta}u)+\frac{n}{v}\sin\phi\sin\beta\sin\gamma\nabla_{\gamma}u\nonumber\\
&:=&G(\nabla^{2}u,\nabla u,\rho,\beta,\gamma)\nonumber
\end{eqnarray}
In conclusion, combining \eqref{inter-flow} with \eqref{bd2}, flow \eqref{mainflow} is equivalent to the following scalar parabolic equation over a spherical cap $\mathbb{S}^{n}_{\phi}(E_{c})$:
\begin{equation}\label{scalflow}
\begin{cases}{}
u_{t}=G(\nabla^{2}u,\nabla u,\rho,\beta,\gamma)& \text{in} \,\,\,\mathbb{S}^{n}_{\phi}(E_{c})\times[0,T), \\
\nabla_{\beta}u=\cos\theta\sqrt{1+|\nabla u|^{2}} &\text{on}\,\,\,\partial\mathbb{S}^{n}_{\phi}(E_{c})\times[0,T),\\
u(\cdot,0)=u_{0}&\text{on}\,\,\,\mathbb{S}^{n}_{\phi}(E_{c}),
\end{cases}
\end{equation}
where $u_{0}:=\log\rho_{0}$, $\rho_{0}$ is only related to the initial hypersurface $\Sigma$ and $G$ is defined by \eqref{inter-flow}.

\section{A priori estimates and convergence}\label{sec3}
The short time existence of flow \eqref{mainflow} is established by the standard PDE theory due to the star-shaped assumption (i.e. $\bar{g}(X_{c}, \nu)>0$) for the initial hypersurface $\Sigma$, Therefore, this flow is transformed into the uniformly parabolic scalar equation \eqref{scalflow}.

In the following we will show the uniform height and gradient estimates for flow \eqref{mainflow}, then the uniform $C^{\infty}$-estimates and the long time existence of solution to the flow follow from the standard parabolic PDE theory. Now we prove that the radial function $u$ has $C^0$-estimates.
\begin{prop}\label{prop3.1}
Let $\Sigma$ be an immersed star-shaped hypersurface with $\theta$-capillary boundary in $\mathcal{P}_{\phi}$. Assume that there exists $R>0$ such that $ \Sigma\subset\widehat{{C}_{\phi,\theta, R}(E_{c})}$ with $\Lambda>0$. Then this property is preserved along flow \eqref{mainflow}. In particular, if $u(x, t)$ solves \eqref{scalflow}, then
\begin{equation}\label{kiisq}
  \|u\|_{C^0\left(\mathbb{S}_{\phi}^n(E_{c}) \times[0, T)\right)} \leq C,
\end{equation}
where $C$ is a constant only depending on the initial value.
\end{prop}
\begin{proof}
From Proposition \ref{propsjjjsj}, we have
\begin{equation}\label{static-1}
 \left(ncV_{n+1}-n\cos\theta \bar{g}({x}_{\phi},\nu)\right)-H\bar{g}(X_{c}, \nu)=0,\quad \text{on}\,\, C_{\phi,\theta,r}(E_{c}),
\end{equation}
that is, it is a static solution to flow \eqref{mainflow} for each $r>0$. Thus the assertion follows from the avoidance principle for the strictly parabolic equation with $\theta$-capillary boundary condition (see e.g \cite[Proposition 4.2]{WW}).
\end{proof}
For the convenience of notation, we use $\sigma$ to denote the metric of $\mathbb{S}_{\phi}^n(E_{c})$. We write $O(s)$ to be the terms that are bounded by $C s$ for some positive constant $C$, which depends only on the $C^0$ norm of $u$.

We let the distance function $d(x):=$ $\operatorname{dist}_{\sigma}\left(x, \partial \mathbb{S}_{\phi}^n(E_{c})\right)$ on $\mathbb{S}_{\phi}^n(E_{c})$ for the spherical metric $\sigma$. Thus $d$ is smooth well-defined function for $x$ near $\partial \mathbb{S}_{\phi}^n(E_{c})$ and $\nabla d=-\partial_\beta$ on $\partial \mathbb{S}_{\phi}^n(E_{c})$, where $\partial_\beta$ is the outward unit normal vector of $\partial \mathbb{S}_{\phi}^n(E_{c})$ in $\mathbb{S}_{\phi}^n(E_{c})$. Extending $d$ to be a smooth function defined in a compact hypersurface $\overline{\mathbb{S}}_{\phi}^n(E_{c})$, then it satisfies
\begin{equation}\label{ddddd}
  d \geq 0, \quad|\nabla d| \leq 1, \quad\text { in } \overline{\mathbb{S}}_{\phi}^n(E_{c}).
\end{equation}

Next we will prove $C^{1}$-estimates of the scalar flow \eqref{scalflow}. Following the basic ideas of Wang-Weng \cite[Proposition 4.3]{WW}, we choose an auxiliary function $\Phi$ to obtain the uniform gradient estimates.

\begin{prop}\label{proposition3.2}
Let $u: \mathbb{S}_{\phi}^{n}(E_{c}) \times[0, T) \rightarrow \mathbb{R}$ solve \eqref{scalflow}. Suppose that
\begin{itemize}
  \item [(i)] there exists an umbilical cap ${C_{\phi,\theta, R}}(E_{c})$ such that $\Sigma\subseteq\widehat{C_{\phi,\theta, R}(E_{c})}$ with $\Lambda>\frac{c(n-1)}{4n}$.

  \item [(ii)]the contact angle $\theta$ satisfies $|\cos\theta|<\frac{4n\Lambda-c(n-1)}{4n\Lambda+c(n-1)}$.
\end{itemize}
Then we have
\begin{equation}\label{C1}
  |\nabla u|(x, t) \leq C,
\end{equation}
for any $(x, t) \in \mathbb{S}_{\phi}^{n}(E_{c}) \times[0, T)$, where $C$ is a positive constant depends only on the initial value.
\end{prop}
\begin{proof}Define the function
\begin{equation}\label{pjs}
  \Phi:=(1+Kd) v+\cos \theta \sigma(\nabla u, \nabla d),
\end{equation}
where $K$ is a positive constant to be determined later. For any $T^{\prime}<T$, assume $\Phi$ attains its maximum value at some point $\left(x_0, t_0\right) \in \bar{\mathbb{S}}_{\phi}^n(E_{c}) \times\left[0, T^{\prime}\right]$.

Following the similar arguments in \cite[Proposition 4.3, Case 1]{WW}, we can choose $K>0$ sufficiently large such that $\Phi$ does not attach its maximum value on $\partial \mathbb{S}_{\phi}^n(E_{c})$, Thus one of two cases happen

$(i)$ \,\,$(x_{0},t_{0})\in\mathbb{S}_{\phi}^n(E_{c})\times\{0\}$ or

$(ii)$ $(x_{0},t_{0})\in\mathbb{S}_{\phi}^n(E_{c})\times(0,T']$.

If case $(i)$ happen, we have
\begin{equation*}
  \sup _{\overline{\mathbb{S}}_{\phi}^n(E_{c}) \times\left[0, T^{\prime}\right]}|\nabla u| \leq C,
\end{equation*}
where $C$ is a positive constant depending only on $n$ and $u_0$.

If case $(ii)$ happen, we choose the geodesic coordinate $\left\{\frac{\partial}{\partial x_i}\right\}_{i=1}^n$ at $x_0$ and assume
$|\nabla u|=u_1>0$, $\left\{u_{\alpha \beta}\right\}_{2 \leq \alpha, \beta \leq n}$ is diagonal. In the following all the computations are deduced at the point $\left(x_0, t_0\right)$. From \eqref{pjs}
$$
0=\nabla_i \Phi=(1+K d) v_i+K d_i v+\cos \theta\left(u_{l i} d_l+u_l d_{l i}\right), \quad\text{for any}\,\, \, 1 \leq i \leq n,
$$
which implies that
\begin{equation}
  \left[(1+K d) \frac{u_1}{v}+\cos \theta d_1\right] u_{11}=-\cos \theta u_{\alpha 1} d_\alpha-\cos \theta u_1 d_{11}-K d_1 v,
\end{equation}
and
\begin{equation}
  \left[(1+Kd) \frac{u_1}{v}+\cos \theta d_1\right] u_{1 \alpha}=-\cos \theta u_{\alpha \alpha} d_\alpha-\cos \theta u_1 d_{1 \alpha}-Kd_\alpha v,\quad \text{for any}\,\, \, 2\leq\alpha\leq n.
\end{equation}

We finish the proof if there is a constant $\delta_{0}>0$ such that $u_{1}(x_{0},t_{0}) <\delta_{0}$. Next we assume that $u_{1}(x_{0},t_{0}) \geq \delta_{0}$. For the convenience of calculation, we denote
\begin{equation}\label{S-formula}
  S:=(1+Kd) \frac{u_1}{v}+\cos \theta d_1,
\end{equation}
then $0<C(\delta_{0}, \theta) \leq S \leq 2+K$ by \eqref{ddddd}. Hence
\begin{eqnarray}\label{hsuhaushaq2}
u_{11} &=&-\frac{1}{S} \cos \theta u_{\alpha 1} d_\alpha-\frac{1}{S}\left(\cos \theta u_1 d_{11}+K d_1 v\right) \\
&=&\frac{\cos ^2 \theta}{S^2} \sum_{\alpha=2}^n d_\alpha^2 u_{\alpha \alpha}+O(v),\nonumber
\end{eqnarray}
and
\begin{eqnarray}\label{hsuhaushaq}
u_{1 \alpha} & =&-\frac{\cos \theta d_\alpha}{S} u_{\alpha \alpha}-\frac{1}{S}\left(\cos \theta u_1 d_{1 \alpha}+K d_\alpha v\right) \\
& =&-\frac{\cos \theta d_\alpha}{S} u_{\alpha \alpha}+O(v),\quad \text{for any}\,\,\, 2 \leq \alpha \leq n.\nonumber
\end{eqnarray}
Set $G:=G(\nabla^{2} u, \nabla u=p, \rho, \beta)$ and $u_{\beta}:=\sigma(\nabla u,\partial_{\beta})$. From \eqref{scalflow}, we see
\begin{eqnarray}
&&\,\, G^{i j}:=\frac{\partial G}{\partial u_{i j}} =\frac{1}{\rho ve^{\omega}}\left(\sigma^{i j}-\frac{u^{i} u^{j}}{v^{2}}\right),\label{Gij}\\
&&\,\,G_{p_{k}}:=\frac{\partial G}{\partial u_{k}}=-\frac{u_{k}}{\rho e^{\omega}v^{3}}\sum_{i,j}\sigma^{ij}u_{ij}+\frac{3u_{k}}{\rho e^{\omega}v^{5}}\sum_{i,j}u_{ij}u_{i}u_{j}-\frac{2}{\rho e^{\omega}v^{3}}\sum_{i}u_{ik}u_{i}\label{GPk}\\
&&\qquad\quad\quad-n\left((\cos\phi\sin\beta-\sin\phi\cos\beta\cos\gamma) \nabla_{\beta}u+\sin\phi\sin\beta\sin\gamma\nabla_{\gamma}u\right)\frac{ u_{k}}{v^{3}}\nonumber\\
&&\qquad\quad\quad+n\sigma(\partial_{k},\partial_{\beta})\left(\frac{\cos\phi\sin\beta}{v}-\frac{c\cos\theta\sin\beta}{\rho}-\frac{\sin\phi\cos\beta\cos\gamma}{v}\right)\nonumber\\
&&\qquad\quad\quad+n\sigma(\partial_{k},\partial_{\gamma})\frac{\sin\phi\sin\beta\sin\gamma}{v}+\left(\frac{2nc}{\rho v}-\frac{nc|\nabla u|^{2}}{\rho v^{3}}\right)u_{k},\nonumber\\
&&\,\,G_{\rho}:=\frac{\partial G}{\partial \rho}=-\frac{c}{\rho^{2}v}\sum_{i,j}\left(\sigma^{i j}-\frac{u^{i} u^{j}}{v^{2}}\right)u_{ij}-\frac{nc}{\rho^{2}v}|\nabla u|^{2}+\frac{nc\cos\theta}{\rho^{2}}(\cos\beta+\sin\beta\nabla_{\beta}u),\label{GFrou}\\
&&\,\,G_{\beta}:=\frac{\partial G}{\partial \beta}=-\frac{1}{v}(\cos\phi\sin\beta-\sin\phi\cos\beta\cos\gamma)\sum_{i,j}\left(\sigma^{i j}-\frac{u^{i} u^{j}}{v^{2}}\right)u_{ij}\\
&&\qquad\quad\quad+\frac{n}{v}(\cos\phi\cos\beta+\sin\phi\sin\beta\cos\gamma)\nabla_{\beta}u\nonumber\\
&&\qquad\quad\quad+\frac{nc\cos\theta}{\rho}(\sin\beta-\cos\beta\nabla_{\beta}u)+\frac{n}{v}\sin\phi\cos\beta\sin\gamma\nabla_{\gamma}u,\nonumber\\
&&\,\,G_{\gamma}:=\frac{\partial G}{\partial \gamma}=-\frac{1}{v}\sin\phi\sin\beta\sin\gamma\sum_{i,j}\left(\sigma^{i j}-\frac{u^{i} u^{j}}{v^{2}}\right)u_{ij}\label{GFga}\\
&&\qquad\quad\quad+\frac{n}{v}(\sin\phi\cos\beta\sin\gamma\nabla_{\beta}u+\sin\phi\sin\beta\cos\gamma\nabla_{\gamma}u).\nonumber
 \end{eqnarray}
By differentiating the first equation in \eqref{scalflow}, we get
\begin{equation}\label{utl}
  u_{t l}=G^{i j} u_{i j l}+G_{p_{i}} u_{i l}+\rho\,G_\rho u_l+G_\beta \sigma\left(\partial_\beta, \partial_l\right)+G_\gamma \sigma\left(\partial_\gamma, \partial_l\right).
\end{equation}
Using the Ricci identity on $\mathbb{S}_{\phi}^n(E_{c})$, we obtain
\begin{equation}\label{sssxsa}
u_{i j l}=u_{l i j}+u_j \sigma_{l i}-u_l \sigma_{i j}.
\end{equation}
It follows that
\begin{equation}\label{sxsq}
u_{t l}=G^{i j} u_{l i j}+G^{i j} u_j \sigma_{li}-\sum_{i=1}^n G^{i i} u_l+G_{p_i} u_{i l}+\rho G_\rho u_{l}+G_{\beta} \sigma\left(\partial_\beta, \partial_l\right)+G_\gamma \sigma\left(\partial_\gamma, \partial_l\right) .
\end{equation}
Now we define a linearized operator as
\begin{equation}\label{sxxzzaa}
\mathcal{L}:=\partial_{t}-G^{i j} \nabla_{i j}-G_{p_i} \nabla_i.
\end{equation}
Hence at $(x_{0},t_{0})$ we have
\begin{eqnarray}
\qquad\,\,\,\,0 \leq \mathcal{L}\Phi &= &\frac{(1+Kd)}{v} u_l\left(u_{l t}-G^{i j} u_{i j j}-G_{p_i} u_{l i}\right)+d_k \cos \theta\left(u_{k t}-G^{i j} u_{k i j}-G_{p_i} u_{k i}\right) \label{summary888}\\
&&+(1+K d)\left(\frac{G^{i j} u_l u_{l i} u_k u_{k j}}{v^3}-\frac{G^{i j} u_{l i} u_{l j}}{v}\right)-\left(2 \cos \theta G^{i j} u_{k i} d_{k j} +2K G^{i j} d_i v_j\right) \nonumber\\
&& -\left(\cos \theta G^{i j} u_k d_{k i j}+K v G^{i j} d_{i j}\right)-G_{p_i}\left(K v d_i +\cos \theta u_k d_{k i}\right) \nonumber\\
&:= & I_1+I_2+I_3+I_4+I_5+I_6 .\nonumber
\end{eqnarray}
Now we calculate above six terms $I_{1}-I_{6}$ one by one.

Firstly, we deal with the term $I_{1}$. By \eqref{sxsq} we have
\begin{eqnarray}\label{equ-nonc-111111ww}
\quad\quad\,\, I_1&=& \frac{(1+K d)}{v} u_l\left(u_{l t}-G^{i j} u_{l i j}-G_{p_i} u_{i l}\right) \\
&=& \frac{(1+Kd)}{v} G^{i j} u_j u_l \sigma_{l i}-\frac{(1+Kd)|\nabla u|^2}{v} \sum_{i=1}^n G^{i i} \nonumber\\
&&+\frac{(1+K d)}{v}\left(\rho G_\rho |\nabla u|^{2}+G_\beta u_{\beta}+G_\gamma u_{\gamma}\right)\nonumber
\end{eqnarray}
Inserting \eqref{Gij}-\eqref{GFga} into \eqref{equ-nonc-111111ww} to get
\begin{eqnarray}\label{equ-nonc-1111}
\quad\quad\,\, I_1
&=&\frac{(1+Kd)}{v^{4}}u_{11}\left[-\frac{c|\nabla u|^{2}}{\rho}-\cos\phi\sin\beta u_{\beta}+\sin\phi\cos\beta\cos\gamma u_{\beta}-\sin\phi\sin\beta\sin\gamma u_{\gamma}\right]\\
&&-\frac{c(1+Kd)}{\rho v^{2}}|\nabla u|^{2}\sum_{\alpha=2}^{n}u_{\alpha\alpha} \nonumber\\
&&+\left[\frac{nc(1+Kd)}{\rho v}|\nabla u|^{2}\cos\theta\sin\beta u_{\beta}-\frac{nc(1+Kd)}{\rho v^{2}}|\nabla u|^{2}u_{1}^{2}\right] \nonumber\\
&&+\left[\frac{(1-n)(1+Kd)}{\rho v^{2}e^{\omega}}|\nabla u|^{2}+\frac{nc(1+Kd)}{\rho v}\cos\theta(\sin\beta-\cos\beta u_{\beta})u_{\beta}\right. \nonumber\\
&&\left.+\frac{(1+Kd)}{v^{2}}(\sin\phi\cos\beta\cos\gamma u_{\beta}-\cos\phi\sin\beta u_{\beta}-\sin\phi\sin\beta\sin\gamma u_{\gamma})\sum_{\alpha=2}^{n}u_{\alpha\alpha}
\right.\nonumber\\
&&\left.+\frac{n(1+Kd)}{v^{2}}(\cos\phi\cos\beta+\sin\phi\sin\beta\cos\gamma)u^{2}_{\beta}+\frac{nc(1+Kd)}{\rho v}|\nabla u|^{2}\cos\theta\cos\beta \nonumber
\right.\nonumber\\
&&\left.+\frac{n(1+Kd)}{v^{2}}(2\sin\phi\cos\beta\sin\gamma u_{\beta}u_{\gamma}+\sin\phi\sin\beta\cos\gamma u^{2}_{\gamma})
\right]\nonumber\\
&:=&I_{11}+I_{12}+I_{13}+I_{14}, \nonumber
\end{eqnarray}
From \eqref{hsuhaushaq2}, we obtain
\begin{eqnarray}\label{equ-nonc-1qq}
\qquad\, I_{11}&=&\frac{(1+Kd)}{v^{4}}u_{11}\left[-\frac{c|\nabla u|^{2}}{\rho}-\cos\phi\sin\beta u_{\beta}+\sin\phi\cos\beta\cos\gamma u_{\beta}-\sin\phi\sin\beta\sin\gamma u_{\gamma}\right]\\
&=&\frac{(1+Kd)}{v^{4}}\left(\frac{\cos^{2}\theta}{S^{2}}\sum_{\alpha=2}^{n}d^{2}_{\alpha}u_{\alpha\alpha}+O(v)\right)\left(-\frac{c|\nabla u|^{2}}{\rho}-\cos\phi\sin\beta u_{\beta}\right)\nonumber\\
&&+\frac{(1+Kd)}{v^{4}}\left(\frac{\cos^{2}\theta}{S^{2}}\sum_{\alpha=2}^{n}d^{2}_{\alpha}u_{\alpha\alpha}+O(v)\right)\left(\sin\phi\cos\beta\cos\gamma u_{\beta}-\sin\phi\sin\beta\sin\gamma u_{\gamma}\right)\nonumber\\
&\leq&O(\frac{1}{v^{2}})\sum_{\alpha=2}^{n}|u_{\alpha\alpha}|+O(\frac{1}{v})\nonumber
\end{eqnarray}
and
\begin{equation}\label{asaas}
  I_{14}=O(\frac{1}{v})\sum_{\alpha=2}^{n}|u_{\alpha\alpha}|+O(v).
\end{equation}
Combining \eqref{sxsq} with \eqref{Gij}-\eqref{GFga}, we calculate the term $I_2$ to get
\begin{eqnarray}\label{equ-nonc-1qqaa}
\qquad\,\, I_{2}&=&d_k \cos \theta\left(u_{k t}-G^{i j} u_{k i j}-G_{p_i} u_{k i}\right) \\
&=&\cos\theta\sigma(\nabla u, \nabla d) \rho G_\rho+\cos \theta G_\beta d_\beta+\cos\theta G^{ij}u_{j}\sigma_{ik}d_{k}+\cos\theta G_\gamma d_\gamma\nonumber\\
&&-\cos\theta\sigma(\nabla u, \nabla d)\sum_{i=1}^{n}G^{ii}\nonumber\\
&=&\left[-\left((\cos\phi\sin\beta-\sin\phi\cos\beta\cos\gamma)d_{\beta}+\sin\phi\sin\beta\sin\gamma d_{\gamma}\right)\frac{\cos\theta}{v^{3}}u_{11}\right.\nonumber\\
&&-\left.\sigma(\nabla u, \nabla d)\frac{c\cos\theta}{\rho v^{3}}u_{11}\right]-\cos\theta\sigma(\nabla u,\nabla d)\frac{c}{\rho v}\sum_{\alpha=2}^{n}u_{\alpha\alpha}\nonumber\\
&&+\left[-\cos\theta\sigma(\nabla u,\nabla d)\frac{nc|\nabla u|^{2}}{\rho v}+nc\cos^{2}\theta\sigma(\nabla u,\nabla d)\frac{\sin\beta}{\rho} u_{\beta}\right]\nonumber\\
&&+\cos\theta\left[\frac{(1-n)}{\rho e^{\omega}v}\sigma(\nabla d,\nabla u)+\frac{nc\cos\theta}{\rho}\sigma(\nabla d,\nabla u)\cos\beta\right.\nonumber\\
&&\quad+\frac{1}{v}(\sin\phi\cos\beta\cos\gamma d_{\beta}-\cos\phi\sin\beta d_{\beta}-\sin\phi\sin\beta\sin\gamma d_{\gamma})\sum_{\alpha=2}^{n}u_{\alpha\alpha}\nonumber\\
&&\quad+\frac{n}{v}(\cos\phi\cos\beta+\sin\phi\sin\beta\cos\gamma)u_{\beta}d_{\beta}+\frac{nc\cos\theta}{\rho}(\sin\beta-\cos\beta u_{\beta})d_{\beta}\nonumber\\
&&\quad\left.+\frac{n}{v}\sin\phi\cos\beta\sin\gamma u_{\gamma}d_{\beta}+\frac{n\sin\phi}{v}(\cos\beta\sin\gamma u_{\beta}+\sin\beta\cos\gamma u_{\gamma})d_{\gamma}\right]\nonumber\\
&:=&I_{21}+I_{22}+I_{23}+I_{24}.\nonumber
\end{eqnarray}
By utilizing \eqref{hsuhaushaq2}, we see
\begin{eqnarray}\label{equ-nonc-1qqaa31}
I_{21}&=&-\left((\cos\phi\sin\beta-\sin\phi\cos\beta\cos\gamma)d_{\beta}+\sin\phi\sin\beta\sin\gamma d_{\gamma}\right.\nonumber\\
&&+\left.c\rho^{-1}\sigma(\nabla u, \nabla d)\right)\cdot\left(\frac{\cos^{2}\theta}{S^{2}}\sum_{\alpha=2}^{n}d_{\alpha}u_{\alpha\alpha}+O(v)\right)\frac{\cos\theta}{ v^{3}}\\
&=&O(\frac{1}{v^{2}})\sum_{\alpha=2}^{n}|u_{\alpha\alpha}|+O(\frac{1}{v})\nonumber
\end{eqnarray}
and
\begin{equation}\label{sasisiqjsqx}
I_{24}=O(\frac{1}{v})\sum_{\alpha=2}^{n}|u_{\alpha\alpha}|+O(v).
\end{equation}
Similar to $I_{1}$ and $I_{2}$, we can also compute to the term $I_{3}$ as
\begin{eqnarray*}
I_{3}&=&(1+Kd)\left(\frac{G^{ij}u_{l}u_{li}u_{k}u_{kj}}{v^{3}}-\frac{G^{ij}u_{li}u_{lj}}{v}\right)\nonumber\\
&=&-\frac{(1+Kd)}{\rho v^{4}e^{\omega}}\left(\frac{u^{2}_{11}}{v^{2}}+2\sum_{\alpha=2}^{n}u^{2}_{1\alpha}\right)-\frac{(1+Kd)}{\rho v^{2}e^{\omega}}\sum_{\alpha=2}^{n}u^{2}_{\alpha\alpha}\nonumber\\
&=&-\frac{(1+Kd)}{\rho v^{4}e^{\omega}}\left(\frac{u^{2}_{11}}{v^{2}}+2\sum_{\alpha=2}^{n}u^{2}_{1\alpha}\right)-(1-\tau)\frac{(1+Kd)}{\rho v^{2}e^{\omega}}\sum_{\alpha=2}^{n}u^{2}_{\alpha\alpha}-\tau\frac{(1+Kd)}{\rho v^{2}e^{\omega}}\sum_{\alpha=2}^{n}u^{2}_{\alpha\alpha}\nonumber\\
&:=&I_{31}+I_{32}+I_{33},\nonumber
\end{eqnarray*}
where $\tau\in(0,1)$ is an indeterminate constant.

From \eqref{hsuhaushaq2} and \eqref{hsuhaushaq}, we have
\begin{eqnarray*}\label{equ-nonc-asaxqqq}
I_{31}&=&-\frac{(1+Kd)}{\rho e^{\omega}}\left[\frac{1}{v^{6}}\left(\frac{\cos^{2}\theta}{S^{2}}\sum_{\alpha=2}^{n}d^{2}_{\alpha}u_{\alpha\alpha}+O(v)\right)^{2}+\frac{2}{v^{4}}\sum_{\alpha=2}^{n}\left(-\frac{\cos\theta}{S}d_{\alpha}u_{\alpha\alpha}+O(v)\right)^{2}\right]\nonumber\\
&=&O(\frac{1}{v^{4}})\sum_{\alpha=2}^{n}|u_{\alpha\alpha}|^{2}+O(\frac{1}{v^{2}}).\nonumber
\end{eqnarray*}
For the remaining terms in \eqref{summary888}, we calculate together as
\begin{eqnarray}
I_{4}+I_{5}+I_{6}&=&-2\cos\theta G^{ij}u_{ki}d_{kj}-2KG^{ij}d_{i}v_{j}-KvG^{ij}d_{ij}\label{456}\\
&&-\cos\theta G^{ij}u_{k}d_{kij}-G_{p_{i}}(Kvd_{i}+\cos\theta u_{k}d_{ki})\nonumber\\
&=&O(\frac{1}{v})\sum_{\alpha=2}^{n}u_{\alpha\alpha}+O(v).\nonumber
\end{eqnarray}
Applying the AM-GM inequality, we compute
\begin{eqnarray}
I_{12}+I_{22}+I_{32}&=&-\frac{c}{\rho v}u_{1}S\sum_{\alpha=2}^{n}u_{\alpha\alpha}-(1-\tau)\frac{(1+Kd)}{\rho v^{2}e^{\omega}}\sum_{\alpha=2}^{n}u^{2}_{\alpha\alpha}\label{equ-nonc-45644334}\\
&\leq&\frac{c^{2}(n-1)}{\delta_{1}}\left(\frac{u_{1}S}{\rho v}\right)^{2}+\frac{1}{4}\delta_{1}\sum_{\alpha=2}^{n}u^{2}_{\alpha\alpha}-(1-\tau)\frac{(1+Kd)}{\rho v^{2}e^{\omega}}\sum_{\alpha=2}^{n}u^{2}_{\alpha\alpha}\nonumber\\
&=&\frac{c^{2}(n-1)}{4}\frac{\rho v^{2}e^{\omega}}{(1-\tau)(1+Kd)}\frac{u^{2}_{1}S^{2}}{\rho^{2}v^{2}}\nonumber\\
&\leq&\frac{c^{2}(n-1)}{4}\frac{e^{\omega}}{(1-\tau)\rho}(1+|\cos\theta|)S u^{2}_{1},\nonumber
\end{eqnarray}
where the third equality we have taken $\delta_{1}=\frac{4(1-\tau)(1+Kd)}{\rho v^{2} e^{\omega}}$; the last inequality we used the fact that $S\leq(1+Kd)(1+|\cos\theta|)$.

On the other hand, by our assumptions, we can fix a constant $a_{0}\in\left(|\cos \theta|, \frac{4n\Lambda-c(n-1)}{4n\Lambda+c(n-1)}\right)$. If $u$ satisfies
\begin{equation*}
  \frac{|\nabla u|^2}{v}-\cos \theta \sin \beta u_\beta<\left(1-a_0\right) u_1,
\end{equation*}
then we have
$$
\frac{|\nabla u|^2}{v}-|\cos \theta| u_1 \leq \frac{|\nabla u|^2}{v}-\cos \theta \sin \beta u_\beta<\left(1-a_0\right) u_1,
$$
which implies
$$
|\nabla u|^2 \leq \frac{\left(|\cos \theta|+1-a_0\right)^2}{1-\left(|\cos \theta|+1-a_0\right)^2},
$$
and hence we are done. Therefore, we next assume that
\begin{equation}\label{kaoooaa}
\frac{|\nabla u|^2}{v}-\cos \theta \sin \beta u_\beta \geq\left(1-a_0\right) u_1.
\end{equation}
Recall that
\begin{equation}\label{lomh}
  I_{13}=\frac{(1+Kd)}{v}|\nabla u|^{2}\left(-\frac{nc}{\rho v}|\nabla u|^{2}+\frac{nc\cos\theta}{\rho}\sin\beta u_{\beta}\right)
\end{equation}
and
\begin{equation}\label{lomha}
  I_{23}=\cos\theta\sigma(\nabla u,\nabla d)\left(-\frac{nc}{\rho v}|\nabla u|^{2}+\frac{nc\cos\theta}{\rho}\sin\beta u_{\beta}\right).
\end{equation}
Hence by \eqref{kaoooaa} we get
\begin{eqnarray}
  I_{13}+I_{23}&=&-\frac{nc S}{\rho}u_{1}\left(\frac{|\nabla u|^{2}}{v}-\cos\theta\sin\beta u_{\beta}\right).\label{eq-111oo}\\
  &\leq&-\frac{ncS}{\rho}(1-a_{0})u^{2}_{1}.\nonumber
\end{eqnarray}
Since $a_{0}\in\left(|\cos \theta|, \frac{4n\Lambda-c(n-1)}{4n\Lambda+c(n-1)}\right)$, we choose
\begin{equation}\label{zaaaaa}
\tau:=\frac{4n\Lambda(1-a_{0})-c(n-1)(1+a_{0})}{8n\Lambda(1-a_{0})}\in(0,1).
\end{equation}
From the definition of $\Lambda$ by \eqref{coord} and $\Sigma\subseteq \widehat{C_{\phi,\theta,R}(E_{c})}$, we have $e^{-\omega}=x_{n+1}\geq\Lambda>0$.

\noindent Therefore, we combine \eqref{equ-nonc-45644334} with \eqref{eq-111oo} to get
\begin{eqnarray}
\qquad(I_{12}+I_{22}+I_{32})+(I_{13}+I_{23})&\leq&\frac{cSu^{2}_{1}}{\rho}\left(\frac{c(n-1)}{4(1-\tau)}e^{\omega}(1+|\cos\theta|)-n(1-a_{0})\right)\\
&\leq&\frac{cSu^{2}_{1}}{\rho}\left(\frac{c(n-1)}{4\Lambda(1-\tau)}(1+a_{0})-n(1-a_{0})\right)\nonumber\\
&\leq&-c_{0}u^{2}_{1},\nonumber
\end{eqnarray}
where $c_0$ is a positive constant depending only on $n, a_0$ and the $C^{0}$ normal of $u$.

Putting all above terms $I_{1}-I_{6}$ into \eqref{summary888}, we obtain
\begin{eqnarray}
0&\leq&I_{1}+I_{2}+I_{3}+I_{4}+I_{5}+I_{6}\nonumber\\
&=&(I_{11}+I_{14})+(I_{21}+I_{24})+I_{31}+I_{33}+(I_{12}+I_{22}+I_{32}+I_{13}+I_{23})+I_{4}+I_{5}+I_{6}\nonumber\\
&\leq&O(\frac{1}{v})\sum_{\alpha=2}^{n}u_{\alpha\alpha}-\tau\frac{(1+Kd)}{\rho v^{2}e^{\omega}}\sum_{\alpha=2}^{n}u^{2}_{\alpha\alpha}+O(v)-c_{0}u^{2}_{1}\nonumber\\
&\leq&\frac{1}{\tilde{\delta}}O(\frac{1}{v^{2}})+\left(4\tilde{\delta}(n-1)-\tau\frac{(1+Kd)}{\rho v^{2}e^{\omega}}\right)\sum^{n}_{\alpha=2}u^{2}_{\alpha\alpha}+O(v)-c_{0}u^{2}_{1}\nonumber\\
&\leq&-c_{0}u^{2}_{1}+O(v),\nonumber
\end{eqnarray}
where the fourth inequality we used the AM-GM inequality and the last inequality we take $\tilde{\delta}=\frac{\tau(1+Kd)}{4(n-1)\rho v^{2}e^{\omega}}$. It yields that
\begin{equation}\label{zxou}
  |\nabla u| \leq C,
\end{equation}
where the positive constant $C$ depending only on the initial data. The proof is completed.
\end{proof}

 From Proposition \ref{prop3.1} and Proposition \ref{proposition3.2}, we can obtain the following uniform height and gradient estimates for the scalar parabolic equation \eqref{scalflow}.
\begin{prop}\label{propc2}Under the same assumptions of Proposition \ref{proposition3.2}, If $u: \bar{\mathbb{S}}_{\phi}^n(E_{c}) \times[0, T) \rightarrow \mathbb{R}$ solves \eqref{scalflow} and $G$ has the form \eqref{inter-flow}.
Then
\begin{equation}\label{jjjjj}
  \|u\|_{C^1\left(\bar{\mathbb{S}}^{n}_{\phi}(E_{c})\times[0, T)\right)} \leq C,
\end{equation}
where the constant $C$ is a positive constant depending on the initial data.
\end{prop}

\begin{prop}\label{C-inf}Let $u$ solve the flow \eqref{scalflow} under the same hypotheses of Proposition \ref{proposition3.2}. Then the solution of $u$ exists for all time and has uniform $C^{\infty}$-estimates.
\end{prop}
\begin{proof}
From the a priori estimates in Proposition \ref{propc2}, we imply that $u$ is uniformly bounded in $C^1(\mathbb{S}_{\phi}^n(E_{c}) \times[0, T))$ and the scalar equation in \eqref{scalflow} is uniformly parabolic.

Set $J(p):=\sigma(p,\partial_{\beta})-\cos\theta\sqrt{1+|p|^{2}}$ for $p\in\mathbb{R}^{n}$. Since $|\cos \theta|<1$, we can directly check that
\begin{equation*}
  \sigma(\nabla_{p}J|_{p=\nabla u},\partial_{\beta})=1-\cos^{2}\theta>0,
\end{equation*}
which means \eqref{scalflow} satisfies the strictly oblique boundary condition. Therefore, the long time existence and uniformly high-order estimates follows from the quasilinear parabolic PDE theory with strictly oblique boundary condition (c.f. \cite[Theorem 13.16]{Lieb} and \cite[Chapter IV, Theorem 5.3]{LSU}).
\end{proof}
Finally, we show the convergence and uniqueness theorems by the ideas in \cite{SWX, WengX} and hence complete the proof of Theorem \ref{mainthm}.

\begin{prop} Let $\Sigma$ be a star-shaped hypersurface with $\theta$-capillary boundary in $\mathcal{P}_{\phi}$. Suppose that
\begin{itemize}
  \item [(i)] there exists an umbilical cap ${C_{\phi,\theta, R}(E_{c})}$ such that $\Sigma\subseteq\widehat{C_{\phi,\theta, R}(E_{c})}$ with $\Lambda>\frac{c(n-1)}{4n}$.

  \item [(ii)]the contact angle $\theta$ satisfies $|\cos\theta|<\frac{4n\Lambda-c(n-1)}{4n\Lambda+c(n-1)}$.
\end{itemize}
Then flow \eqref{mainflow} smoothly converges to a uniquely determined umbilical hypersurface as $t \rightarrow+\infty$.
\end{prop}
\begin{proof}
The $C^{0}$-estimates and $C^{1}$-estimates imply that the star-shapedness is preserved along the flow \eqref{mainflow}, i.e. $\bar{g}\left(X_{c}, \nu\right) \geq \tilde{c}>0$,

From \eqref{energy-1} we know energy functional $\mathcal{E}(t)$ is non-increasing and
\begin{equation}\label{energy-2223}
\frac{d}{d t} \mathcal{E}(t)=-\frac{1}{n-1} \int_{\Sigma_{t}} \sum_{1 \leq i<j \leq n}\left(\kappa_{i}-\kappa_{j}\right)^{2} \bar{g}\left(X_{c}, \nu\right) d A_{t}\leq0,
\end{equation}
where $\{\kappa_{i}(t)\}_{i=1}^{n}$ are the principal curvatures of $\Sigma_{t}$.

\noindent It follows from the long-time existence and uniform $C^{\infty}$-estimates, we can see
\begin{equation}\label{energy-2223ww}
-\int_{0}^{\infty}\frac{d}{d t} \mathcal{E}(t)dt=\mathcal{E}(0)-\mathcal{E}(\infty)<+\infty.
\end{equation}
Hence we have
\begin{equation}\label{energy-222w5}
\int_{\Sigma_{t_{k}}} \sum_{1 \leq i<j \leq n}\left(\kappa_{i}-\kappa_{j}\right)^{2} \bar{g}\left(X_{c}, \nu\right) d A_{t}\rightarrow0, \,\,\text{as}\,\, t_{k}\rightarrow+\infty.
\end{equation}
Since $\bar{g}(X_{c}, \nu)\geq \tilde{c}>0$, there exists a convergent subsequence satisfying
\begin{equation}\label{energy-2dw5}
\sum_{1 \leq i<j \leq n}\left(\kappa_{i}-\kappa_{j}\right)^{2} \bar{g}\left(X_{c}, \nu\right)=0, \,\,\text{as}\,\, t_{k_{l}}\rightarrow+\infty.
\end{equation}
Therefore $x(\cdot, t)$ smoothly subconverges to an umbilical hypersurface with $\theta$-capillary boundary.

Finally we show that the above limit umbilical hypersurface is unique. Denote $C_{\phi, \theta, r_{\infty}}(E_{\infty})$ to be an umbilical cap with radius $r_{\infty}$ around $E_\infty$ in $\mathcal{P}_{\phi}$ as the limits of $x(\cdot, t)$. Let $r(\cdot, t)$ be the radius of an umbilical cap around $E_{c}$ passing through the point $x(\cdot, t)$. Since the enclosed volume is preserved along the flow \eqref{mainflow} and it is strictly monotone with respect to the radius $r$, thus $r_{\infty}$ is independent of the choice of the subsequence of $t$.

Now we prove the uniqueness, i.e. $E_{\infty}=E_{c}$. Due to the barrier estimates from Proposition \ref{prop3.1}, we have
\begin{equation}\label{barrier}
  r_{\max }(t):=\max r(\cdot\,, t)=r\left(\xi_{t}, t\right),
\end{equation}
is non-increasing with respect to $t$, which implies $\lim\limits_{t\rightarrow+\infty} r_{\max}(t)$ exists.

Claim that
\begin{equation}\label{eq124}
  \lim_{t \rightarrow+\infty} r_{\max }(t)=r_{\infty}.
\end{equation}
By contradiction. If not, then there exists $\epsilon>0$ such that
\begin{equation}\label{eq125}
  \frac{1}{r_{\infty}}-\frac{1}{r_{\max}(t)}>\frac{\epsilon}{cn},
\end{equation}
for $t$ large enough. Note that $r(\xi_{t}, t)$ satisfies
\begin{equation}\label{jbvg}
  2\langle x,E_{c}\rangle-2r\cos\theta\langle x,E_{\phi}\rangle=|x|^{2}+c^{2}-2cr\cos\phi\cos\theta-r^{2}\sin^{2}\theta.
\end{equation}
By taking the time $t$ derivative for \eqref{jbvg}, we have
\begin{eqnarray}\label{eq678}
(r\sin^{2}\theta+c\cos\theta\cos\phi-\cos\theta\langle x,{E}_{\phi}\rangle)\partial_{t}r=\langle\partial_{t}x,x-(E_{c}-r\cos\theta{E}_{\phi})\rangle,
\end{eqnarray}

Next we calculate at point $\left(\xi_t, t\right)$. Since $\Sigma_t$ is tangential to $C_{\phi,\theta, r_{\max}}(E_{c})$ at $\left(\xi_t, t\right)$, which implies
\begin{alignat}{2}
\left(\nu\right)_{\Sigma_{\mathrm{t}}}\left(\xi_{\mathrm{t}}, t\right)=\left(\nu\right)_{C_{\phi,\theta, r_{\max }(E_{c})}}=x_{n+1}\cdot\frac{x-(E_{c}-r_{\max}(t)\cos\theta {E}_{\phi} )}{r_{\max}(t)}.\label{jsjsj}
\end{alignat}
Utilizing \eqref{eq678}-\eqref{jsjsj} and the flow \eqref{mainflow}, we get
\begin{eqnarray}\label{eq678wdsss}
&&(r_{\max}(t)\sin^{2}\theta+c\cos\theta\cos\phi-\cos\theta\langle x,{E}_{\phi}\rangle)\partial_{t}r_{\max}(t)\\
&=&\langle\partial_{t}x, x-(E_{c}-r_{\max}\cos\theta {E}_{\phi})\rangle\nonumber\\
&=&f\langle\nu, x-(E_{c}-r_{\max}\cos\theta{E}_{\phi})\rangle\nonumber\\
&=&x_{n+1}r_{\max}(t)(ncV_{n+1}-n\cos\theta \bar{g}({x}_{\phi},\nu)-H\bar{g}(X_{c},\nu)).\nonumber
\end{eqnarray}
From \eqref{Cr}, on $C_{\phi,\theta, r_{\max}}(E_{c})$ we have
\begin{equation}\label{static1}
\frac{cV_{n+1}-\cos\theta\bar{g}({x}_{\phi},\nu)}{\bar{g}\left(X_{c}, \nu\right)}=\kappa=\left(\frac{c}{r_{\max }}-\cos\phi\cos\theta\right),
\end{equation}
where $\kappa$ is the principal curvature of $C_{\phi,\theta, r_{\max}}(E_{c})$. Since $x(\cdot, t)$ and ${C}_{\phi,\theta, r_{\max }}(E_{c})$ have the same normal vector at $(\xi_{t}, t)$, we obtain
\begin{eqnarray}
  &&(r_{\max}(t)\sin^{2}\theta+c\cos\theta\cos\phi-\cos\theta\langle x,{E}_{\phi}\rangle)\partial_{t}r_{\max}(t)\label{eq456}\\
  &=&x_{n+1}r_{\max}(t)\left(\frac{nc}{r_{\max}}-n\cos\phi\cos\theta-H\right)\bar{g}(X_{c},\nu).\nonumber
\end{eqnarray}
Note that there exists a constant $c_{1}>0$ such that
\begin{equation}\label{uyhhs}
  r_{\max}(t)\sin^{2}\theta+c\cos\theta\cos\phi-\cos\theta\langle x,{E}_{\phi}\rangle\geq c_{1}>0.
\end{equation}
In fact, by \eqref{jbvg} we have
\begin{equation}\label{kiooq-9}
  (c\cos\theta\cos\phi-\cos\theta\langle x,{E}_{\phi}\rangle)=\frac{|x-E_{c}|^{2}-r^{2}\sin^{2}\theta}{2r}.
\end{equation}
Therefore,
\begin{eqnarray}
(r\sin^{2}\theta+c\cos\theta\cos\phi-\cos\theta\langle x,{E}_{\phi}\rangle)&=&r\sin^{2}\theta+\frac{|x-E_{c}|^{2}-r^{2}\sin^{2}\theta}{2r}\\
&=&\frac{1}{2r}(|x-E_{c}|^{2}+r^{2}\sin^{2}\theta)\nonumber\\
&\geq&\frac{r}{2}\sin^{2}\theta>0.\nonumber
\end{eqnarray}
Since $x(\cdot, t)$ converges to ${C}_{\phi,\theta, r_{\infty}}\left(E_{\infty}\right)$ and $r_{\infty}$ is uniquely determined, we have
\begin{equation*}
  \lim_{t\rightarrow+\infty} H(t) = n\left(\frac{c}{r_{\infty}}-\cos\phi\cos\theta\right).
\end{equation*}
Namely, there exists $T_{0}>0$ such that for any $t>T_{0}$, it holds
\begin{equation}\label{eq234}
  n\left(\frac{c}{r_{\infty}}-\cos\phi\cos\theta\right)-H<\frac{\epsilon}{2} .
\end{equation}
Combining \eqref{eq234} with \eqref{eq125}, we get
\begin{equation}\label{axmhhh}
  n\left(\frac{c}{r_{\max}(t)}-\cos\phi\cos\theta\right)-H< n\left(\frac{c}{r_{\infty}}-\cos\phi\cos\theta\right)-H-\epsilon<-\frac{\epsilon}{2},
\end{equation}
for any $t>T_{0}$. By $C^{0}$ and $C^{1}$-estimates we know that $x_{n+1}\bar{g}(X_{c},\nu)$ in \eqref{eq456} has uniformly positive lower bound.
Then for any $t>T_{0}$, we obtain
\begin{equation}
  \partial_{t} r_{\max}(t) \leq-C \epsilon,
\end{equation}
where $C$ is some universal positive constant. However, we get a contradiction due to the fact $\lim\limits_{t \rightarrow+\infty} \partial_{t} r_{\max}(t)=0$. The claim \eqref{eq124} is true. Similarly, we can also show
\begin{equation}\label{rminimal}
\lim _{t \rightarrow+\infty} r_{\min}(t)=r_{\infty} .
  \end{equation}
By \eqref{rminimal} and \eqref{eq124}, we obtain that $\lim\limits _{t \rightarrow +\infty} r(\cdot, t)=r_{\infty}$ and hence the uniqueness has been proved.
\end{proof}

\

{\bf Acknowledgements.} The author would like to thank Prof. Haizhong Li, Prof. Guofang Wang and Prof. Chao Xia for their constant support and their interest on this topic. The author is supported by the National Natural Science Foundation of China (No.12501062).

\

\end{document}